\documentclass[11pt]{article}
\usepackage[margin=1.05in]{geometry}
\usepackage{amsmath,amssymb,amsthm,bm,booktabs,longtable}
\usepackage{needspace}
\usepackage{tikz}
\usepackage[hidelinks]{hyperref}
\allowdisplaybreaks[2]
\theoremstyle{plain}
\newtheorem{theorem}{Theorem}
\newtheorem{lemma}[theorem]{Lemma}
\newtheorem{proposition}[theorem]{Proposition}

\theoremstyle{definition}
\newtheorem{definition}{Definition}
\theoremstyle{remark}
\newtheorem{remark}{Remark}
\newcommand{\ii}{\mathrm{i}}
\newcommand{\e}{\mathrm{e}}
\newcommand{\tr}{\operatorname{Tr}}
\title{Subwavelength elastic resonances and forced scattering of four closely spaced hard spheres}
\author{Youzi He}
\date{}
\hypersetup{pdftitle={Resonant modes of four hard inclusions within a soft elastic material},pdfsubject={Subwavelength elastic resonances},pdfkeywords={elastic resonance, rigid motion, narrow gap}}
\begin{document}
\maketitle
\begin{abstract}
We study subwavelength elastic resonances and forced scattering for four identical stiff, dense balls of radius $R$ in $\mathbb{R}^3$. The balls occupy the vertices of a square with nearest distance $\epsilon>0$ in an isotropic elastic background. Relative to background Lam\'e parameters $(\lambda,\mu)$ and density $\rho$, the inclusions have parameters $\delta^{-1}(\lambda,\mu)$ and density $\sigma^{-1}\rho$ with $0<\delta/\sigma\le\tau_*^2$. We consider the joint regime $\epsilon/R\to0$ and $\sigma\ell_\epsilon\to0$, where $\ell_\epsilon=1+\log(R/\epsilon)$. Formulating the problem on a fixed ball by its exterior traction operator yields $24$ outgoing resonances with positive real part. Counted with algebraic multiplicity, all satisfy $\operatorname{Im}\omega<0$ and $c\sqrt\sigma\le|\omega|\le C\sqrt{\sigma\ell_\epsilon}$. For fixed $\epsilon>0$, they satisfy $\omega_j=\sqrt{\sigma g_j/\rho}+O_\epsilon(\sigma)$ as $\sigma\to0$, where $g_1,\dots,g_{24}$ solve $\mathbb V\bm c=g\mathbb U\bm c$ on piecewise rigid motions. Here $\mathbb V$ and $\mathbb U$ are the exterior static energy and interior mass matrices. The $D_{4h}$ symmetry reduces this system to real symmetric blocks of order at most three. As $\epsilon/R\to0$, twelve eigenvalues diverge as $\frac{3}{4R^2}d_j\log(R/\epsilon)+O(1)$, where each $d_j>0$ is an explicit constant depending only on $\lambda$ and $\mu$. The remaining twelve stay uniformly bounded above and below by positive constants. We also decompose the outgoing spherical solution spaces of degree $n\le2$ under $D_{4h}$. Uniformly in $\epsilon$, every unit longitudinal plane wave excites an interior displacement of order at least $\sigma^{-1/2}$ at a real frequency of order $\sqrt\sigma$. At fixed $\epsilon>0$, we establish amplification bounds and explicit $H^1(D)^3$ leading displacement profiles near excited eigenfrequencies.
\end{abstract}

\section{Introduction}\label{sec1}

Subwavelength resonances arise when inclusions with high contrast oscillate at wavelengths much larger than their geometric size. These oscillations produce strong field localization and enable effective negative material parameters in composite media. Following the landmark experimental work on locally resonant sonic materials using dense coated spheres \cite{LiuEtAl2000}, analytic models of effective dynamic mass density and modified elastodynamics were developed \cite{LiuChanSheng2005,MW2007}. A broad mathematical theory of subwavelength resonances in acoustic, electromagnetic, and elastic media has since emerged \cite{Ammarietal,AK2007}. In acoustics, potential theory combined with the operator Rouch\'e theory of Gohberg and Sigal \cite{GS1971} has yielded explicit characterizations of Minnaert resonances for gas bubbles \cite{AFGLZ2018}. This framework has also been used to study phononic bandgaps \cite{AFYZ2017}, double negative effective media \cite{AFLYZ2019}, and eigenfrequency separation for closely spaced resonator pairs \cite{ADY2020}. Analogous resonance mechanisms have been established for bubbles and negative parameter structures in elastic solids \cite{LLZ2022,LLZ2023}. In the elastic transmission setting studied here, each inclusion is simultaneously much stiffer and much denser than the surrounding background. The large stiffness contrast suppresses interior strain at low frequencies, so the interior displacement is nearly a rigid motion on each component. Meanwhile, the large density contrast balances rigid inertia against the exterior static elastic energy. When multiple inclusions are placed close together, their translations and rotations couple strongly across the intermediate gaps, and the cluster geometry governs the collective spectrum.

Mathematical progress on hard elastic inclusions in three dimensions has advanced systematically from single scatterers to interacting pairs. For a single hard inclusion, Li and Zou \cite{LZ} reduced the resonance problem to the six dimensional space of rigid motions. They derived asymptotic formulas for the six resonant frequencies and established resonant field enhancement under plane wave incidence. Chen et al. \cite{CGLR} introduced a variational framework based on the exterior traction operator to characterize elastic resonances and connect scattering amplification to the complex spectrum. More recently, Li and Xu \cite{LX} analyzed two closely spaced hard inclusions in three dimensions. They established twelve collective subwavelength modes and quantified the stress concentration in the narrow gap between the two bodies. Their analysis draws on the static gradient and stress concentration theory for nearly touching hard inclusions in linear elasticity developed in \cite{BLL2015,BLL, KY2019}.

In this paper, we study four identical hard spherical inclusions of radius $R$ centered at the vertices of a square in $\mathbb R^3$. Adjacent balls are separated by a gap $\epsilon>0$. Moving from a single inclusion or a pair of balls to a square cluster introduces a new geometric mechanism. Every inclusion borders two narrow gaps with mutually orthogonal axes, forming a closed cycle of four contacts. A rigid motion that relieves the displacement jump across one gap can induce a jump across an adjacent perpendicular gap. Consequently, the collective modes depend on global compatibility around the square. The space of piecewise rigid motions therefore exhibits a richer symmetry structure and spectral splitting than an isolated contact.

The main contributions of this work are threefold. First, we establish the asymptotics of the $24\times24$ interior mass matrix $\mathbb U$ and exterior static stiffness matrix $\mathbb V$ on the space $\mathcal U$ of piecewise rigid motions as $\epsilon/R\to0$. Each of the four gaps contributes a positive semidefinite quadratic form of rank $3$ in the relative rigid displacement at the gap midpoint. Their sum has rank $12$, which yields an explicit logarithmic approximation of $\mathbb V$ with an $O(1)$ remainder.

Second, we establish a uniform resonance count and a complete spectral classification of all $24$ modes. We consider the joint regime $\epsilon/R\to0$ and $\sigma\ell_\epsilon\to0$, where $\ell_\epsilon=1+\log(R/\epsilon)$. To handle degenerating gaps, we enclose the inclusions $D$ in a fixed ball $B$ and reformulate the transmission problem using the exterior traction operator on $\partial B$. Because $\partial B$ remains uniformly separated from $D$, this approach isolates the inertia on $\mathcal U$ without estimating $(\bm S_D^\omega)^{-1}$ inside the gaps. A homotopy argument and the argument principle then show that the system has exactly $24$ resonances with $\operatorname{Re}\omega>0$ and $|\omega|<r_0$, counted with algebraic multiplicity. All of these resonances satisfy $\operatorname{Im}\omega<0$ and $c\sqrt\sigma\le|\omega|\le C\sqrt{\sigma\ell_\epsilon}$. For each fixed $\epsilon>0$, they satisfy $\omega_j=\sqrt{\sigma g_j/\rho}+O_\epsilon(\sigma)$ as $\sigma\to0$, where $g_1,\dots,g_{24}$ are the eigenvalues of $\mathbb V\bm c=g\mathbb U\bm c$. Using the symmetry group $D_{4h}$, we construct an orthonormal basis that reduces this system to real symmetric blocks of order at most three. Combining this reduction with the logarithmic asymptotics of $\mathbb V$, we prove that the $24$ eigenvalues split evenly as $\epsilon/R\to0$. Twelve eigenvalues diverge as $\frac{\pi R}{m}d_j\log(R/\epsilon)+O(1)$ with explicit coefficients $d_j$, while the other twelve stay uniformly bounded above and below by positive constants.

Third, we study the exterior multipole structure and forced scattering response. Using the $D_{4h}$ symmetry of the square, we decompose the outgoing spherical solution spaces of $\mathcal L_{\lambda,\mu}u+\rho\omega^2 u=0$ for angular degree $n\le2$. We also evaluate the boundary integral of the static layer densities on the rigid motion eigenvectors and prove that this integral can be nonzero only in the $E^+$ and $A_1^-$ sectors. Applying the ball formulation to the forced problem, we treat any unit longitudinal plane wave with polarization $\bm p$. We prove the existence of a real frequency $\omega_*\asymp\sqrt\sigma$ at which $\|u\|_{L^2(D)^3}\ge c\sigma^{-1/2}$, uniformly in $\epsilon$, $\delta$, $\sigma$, and $\bm p$. At fixed $\epsilon>0$, we reduce the transmission problem to $\mathcal U$ and express the leading $O(\omega)$ term of the reduced matrix through the boundary integral matrix $\mathsf F$. This reduction yields an algebraic excitation criterion at each leading resonant frequency $\omega_g=\sqrt{\sigma g/\rho}$, together with $O_{\epsilon,g,\bm p}(\sigma^{-1/2})$ amplification and $H^1(D)^3$ eigenspace concentration. Whenever the restricted matrix $F_g$ has full column rank, we also obtain explicit leading displacement profiles with exact $L^2(D)^3$ peak norms. Finally, we show that a standing longitudinal wave isolates the $E_x^+$ sector and selectively excites its bounded mode even when accidental degeneracies occur.

The remainder of the paper is organized as follows. Section~\ref{sec2} formulates the elastic transmission problem, recalls the potential representation, and proves the asymptotic characterization of $\mathbb U$ and $\mathbb V$. Section~\ref{sec:symmetry} establishes the uniform resonance count, performs the $D_{4h}$ symmetry reduction, and determines the eigenvalue splitting as $\epsilon/R\to0$. Section~\ref{sec:field} derives the exterior multipole decompositions, the uniform amplification under longitudinal plane waves, and the resonant displacement asymptotics at fixed $\epsilon>0$. 

\section{Mathematical formulation}\label{sec2}
\begin{figure}[tbp]
\centering
\begin{tikzpicture}[x=0.90cm,y=0.90cm,font=\small,
  body/.style={draw=black,fill=black!6,line width=.65pt},
  dim/.style={<->,>=stealth,thin}]
  \begin{scope}
    \foreach \x/\y/\k in {-1.25/1.25/1,1.25/1.25/2,1.25/-1.25/3,-1.25/-1.25/4}{
      \draw[body] (\x,\y) circle[radius=.98];
      \fill (\x,\y) circle[radius=.035];
      \node[above=1pt] at (\x,\y) {$D_{\k}$};
    }
    \draw[dim] (-.27,1.25) -- (.27,1.25);
    \node[above=1pt] at (0,1.25) {$\epsilon$};
    \draw[->,>=stealth] (-1.25,-1.25) -- ++(-.693,-.693)
       node[pos=.58,above left=-1pt] {$R$};
    \fill (0,0) circle[radius=.027] node[below=1pt] {$O$};
    \node[anchor=base] at (0,-2.79) {(a) Square configuration};
  \end{scope}
  \begin{scope}[xshift=5.35cm]
    \draw[body] (-2.12,-1.78) -- ({-3.82653+sqrt(9-1.78^2)},-1.78)
      -- plot[variable=\t,domain=-1.78:1.78,samples=60] ({-3.82653+sqrt(9-\t*\t)},\t)
      -- (-2.12,1.78) -- cycle;
    \draw[body] (2.12,-1.78) -- ({3.82653-sqrt(9-1.78^2)},-1.78)
      -- plot[variable=\t,domain=-1.78:1.78,samples=60] ({3.82653-sqrt(9-\t*\t)},\t)
      -- (2.12,1.78) -- cycle;
    \draw[->,>=stealth] (-1.47,0) -- (1.78,0) node[above] {$s$};
    \draw[->,>=stealth] (0,-1.47) -- (0,2.03) node[above] {$r$};
    \node at (-1.51,.60) {$D_1$};
    \node at (1.51,.60) {$D_2$};
    \draw[dim] ({-3.82653+sqrt(9-1.1^2)},1.1) -- ({3.82653-sqrt(9-1.1^2)},1.1);
    \node[fill=white,inner sep=1pt,above=2pt] at (0,1.1) {$h(r)$};
    \fill (0,0) circle[radius=.032];
    \node[anchor=north east,inner sep=2.3pt] at (-.015,-.02) {$p_{12}$};
    \node[anchor=base] at (0,-2.79) {(b) Section through the gap};
  \end{scope}
\end{tikzpicture}
\caption{(a) the sections of the four balls by $z=0$; (b) an enlarged view of the gap between $D_1$ and $D_2$.}
\label{fig:square-neck}
\end{figure}
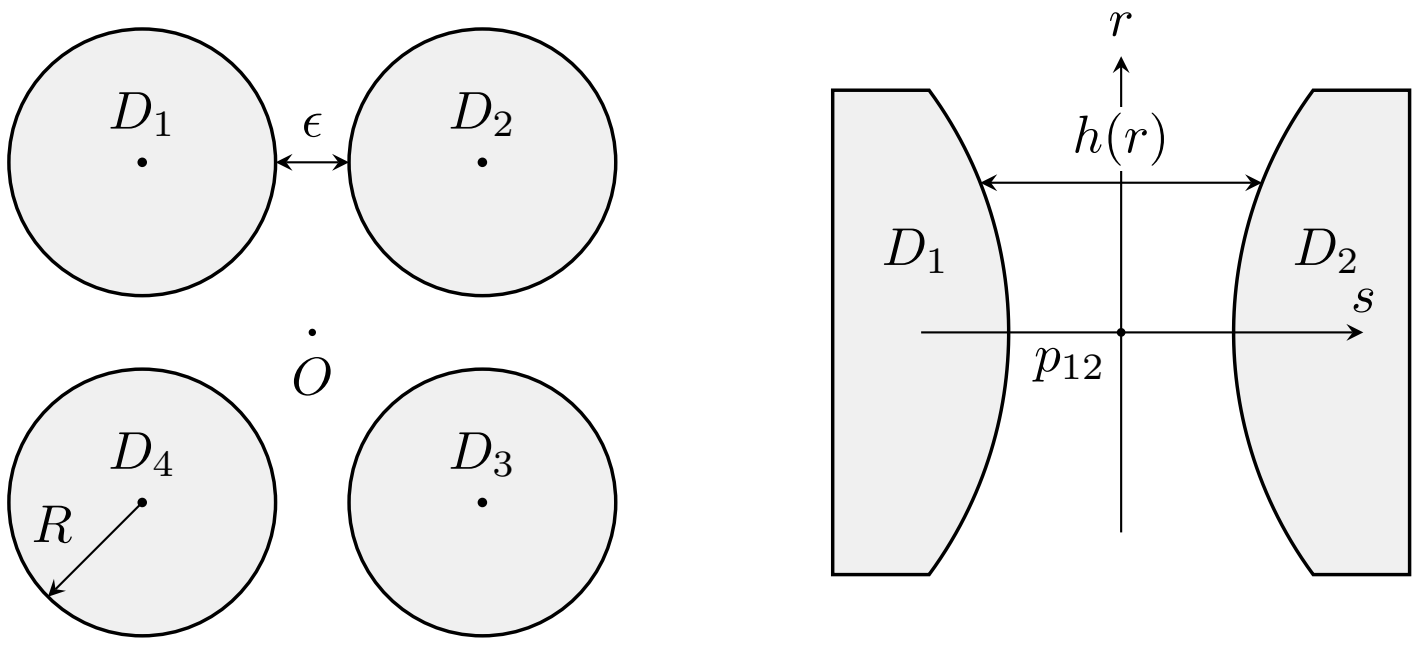

Let $D=\bigcup_{l=1}^4D_l$, where $D_l$ are open balls of radius $R$ with centers
\[
 \bm c^1=(-a,a,0),\quad \bm c^2=(a,a,0),\quad
 \bm c^3=(a,-a,0),\quad \bm c^4=(-a,-a,0),
\]
where $a=R+\epsilon/2$.
The four nearest-neighbor gaps have width $\epsilon$. The diagonally opposite balls remain a fixed positive distance apart as $\epsilon\rightarrow0$. Figure~\ref{fig:square-neck} gives the geometry. The background has density $\rho>0$ and Lam\'e parameters satisfying $\mu>0$ and $3\lambda+2\mu>0$. In the balls these parameters are
\begin{equation}\label{eq:contrast}
 (\widetilde\lambda,\widetilde\mu)=\delta^{-1}(\lambda,\mu),\qquad
 \widetilde\rho=\sigma^{-1}\rho,\qquad
 0<\tau=\sqrt{\delta/\sigma}\le\tau_* .
\end{equation}
The radius, background parameters and $\tau_*$ are fixed. We allow the positive contrasts $\delta,\sigma$ to tend to zero, including paths along which $\tau\to0$.

For a displacement $u$ put $e(u)=(\nabla u+\nabla u^\top)/2$,
$\mathbb C e=\lambda\operatorname{tr}(e)I+2\mu e$,
$\mathcal L_{\lambda,\mu}u=\operatorname{div}(\mathbb C e(u))$ and
$\partial_{\bm\nu}u=(\mathbb C e(u))\bm\nu$, where $\bm\nu$ points out of $D$.
Let $u^i$ be an entire solution of the background elastic equation. Then the total displacement field $u$ satisfies
\begin{equation}\label{eq:elas_system}
\begin{cases}
 \mathcal L_{\lambda,\mu}u+\rho\tau^2\omega^2u=0 &\text{in }D,\\
 \mathcal L_{\lambda,\mu}u+\rho\omega^2u=0 &\text{in }\mathbb R^3\setminus\overline D,\\
 u_-=u_+,\quad \partial_{\bm\nu}u_-=\delta\,\partial_{\bm\nu}u_+
       &\text{on }\partial D,\\
 u-u^i\ \text{is outgoing}.&
\end{cases}
\end{equation}
Here the subscripts denote interior and exterior traces, respectively. Denote $c_p=\sqrt{(\lambda+2\mu)/\rho}$, $c_s=\sqrt{\mu/\rho}$, and $k_\alpha=\omega/c_\alpha$ for $\alpha=p,s$. Let $v=u-u^i$. At real positive frequency define its compressional
and shear parts by $v_p=-k_p^{-2}\nabla\operatorname{div}v$ and
$v_s=v-v_p$, respectively. The outgoing Kupradze condition is
$\partial_r v_\alpha-\ii k_\alpha v_\alpha=o(r^{-1})$,
for $\alpha=p,s$, uniformly in direction as $r=|x|\to\infty$.
At complex frequencies we use the analytic continuation of the outgoing solution from $\operatorname{Im}\omega>0$.

In this work, we mainly employ potential theory to analyze system \eqref{eq:elas_system}. Accordingly, we first introduce the outgoing fundamental tensor $\bm\Gamma^{\omega}$ of the operator $ \mathcal L_{\lambda,\mu}+\rho\omega^2$ in three dimensions
\begin{equation}\label{eq:funda_sol}
( \Gamma_{ij}^{\omega})_{i,j=1}^3(x)=-\frac{\delta_{ij}\e^{\ii k_s |x|}}{4\pi\mu |x|}
 +\frac{1}{4\pi\rho\omega^2}\partial_i\partial_j
          \frac{\e^{\ii k_p|x|}-\e^{\ii k_s|x|}}{|x|}.
\end{equation}
The static limit is the Kelvin tensor. The single-layer potential and its conormal Neumann--Poincar\'e operator are
\[
\begin{aligned}
 \bm S_D^\omega[f](x)
 &=\int_{\partial D}\bm\Gamma^\omega(x-y)f(y)\,dS_y ,
 &&x\notin\partial D,\\
 \bm K_D^{\omega,*}[f](x)
 &=\operatorname{p.v.}\int_{\partial D}
   \bigl(\partial_{\bm\nu(x)}\bm\Gamma^\omega(x-y)\bigr)f(y)\,dS_y ,
 &&x\in\partial D .
\end{aligned}
\]
The conormal derivative acts on each column of the tensor in the variable $x$, with $\bm\nu(x)$ pointing out of $D$. The traction satisfies the jump relation
\begin{equation}\label{eq:jump}
 \partial_{\bm\nu}\bm S_D^\omega[f]\big|_{\pm}
      =(\pm\tfrac12 I+\bm K_D^{\omega,*})f .
\end{equation}
We omit the superscript at zero frequency. Let $\tr$ denote
the boundary trace on $\partial D$. When used as a boundary
operator the single layer denotes its trace. Based on the potential theory presented above, the solution to the system \eqref{eq:elas_system} can be written as
\begin{align}
 u_-&=\bm S_D^{\tau\omega}[\phi],&
 u_+&=u^i+\bm S_D^\omega[\psi],\label{eq:int_repre}\\
 \mathcal A(\omega)&=
 \begin{pmatrix}
 \bm S_D^{\tau\omega}&-\bm S_D^\omega\\
 -\tfrac12 I+\bm K_D^{\tau\omega,*}&-\delta(\tfrac12 I+\bm K_D^{\omega,*})
 \end{pmatrix},&
 \mathcal A(\omega)\binom{\phi}{\psi}
 &=\binom{\tr u^i}{\delta\partial_{\bm\nu}u^i}.\label{eq:A_F}
\end{align}
Here $u_-$ and $u_+$ denote the interior and exterior fields. The natural energy spaces for the layer densities and displacement traces are
$H^{-1/2}(\partial D)^3$ and $H^{1/2}(\partial D)^3$, respectively.
For each fixed positive gap the components of $\partial D$ are smooth,
and elliptic regularity identifies the kernel of the transmission
operator on the energy spaces with its kernel on
$L^2(\partial D)^3\times L^2(\partial D)^3$.
We use the latter spaces in the following definition, as in
\cite[Definition~2.1]{LZ}. 

\begin{definition}\label{def:resonance}
A nonzero complex frequency $\omega$ with
$|\omega|\ll1$ is a \emph{subwavelength resonant frequency}
of \eqref{eq:elas_system} if the operator $\mathcal A(\omega)$
defined in \eqref{eq:A_F} has a nontrivial kernel in
$L^2(\partial D)^3\times L^2(\partial D)^3$.
\end{definition}

A traction-free static solution in a ball has zero strain by Green's identity and strong convexity. It is therefore a rigid motion. For $(\bm b_l,\bm r_l)\in\mathbb C^6$,
$1\le l\le4$, order the coefficients as
$\bm c=(\bm b_1,\bm r_1,\dots,\bm b_4,\bm r_4)^\top$.
On the disconnected set $D$ the corresponding rigid motions form the space
\begin{equation}\label{eq:u_c}
\mathcal U=\{u_{\bm c}:u_{\bm c}(x)=
\bm b_l+x\times\bm r_l
\text{ in }D_l,\ 
(\bm b_l,\bm r_l)\in\mathbb C^6,\quad
1\le l\le4\}.
\end{equation}
Let $\bm e_1,\bm e_2,\bm e_3$ be the Cartesian unit vectors,
and let $\bm1_{D_l}$ denote the characteristic function of $D_l$.
On each ball the six basis fields, indexed by $i=1,2,3$, are
\begin{equation}\label{eq:span_U}
 \bm\alpha^{l,i}=\bm e_i\bm1_{D_l},\qquad
 \bm\alpha^{l,i+3}=(x\times\bm e_i)\bm1_{D_l}.
\end{equation}
We use the single index $p=6(l-1)+i$, $1\le i\le6$, and write $\bm\alpha^p, p=1,2,\dots,24$ for the field or its trace.
The static single-layer boundary operator
$\bm S_D:H^{-1/2}(\partial D)^3\to H^{1/2}(\partial D)^3$
is invertible \cite{Ammarietal0,DahlbergKenigVerchota}.

\begin{lemma}\label{le:kernel}
For $1\le p\le24$, define
$\bm\zeta^p=\bm S_D^{-1}(\bm\alpha^p|_{\partial D})$.
Then
\[
\ker_{L^2(\partial D)^3}\bigl(-\tfrac12 I+\bm K_D^*\bigr)
=\operatorname{span}\{\bm\zeta^1,\ldots,\bm\zeta^{24}\}.
\]
\end{lemma}
\begin{proof}
Let $f\in L^2(\partial D)^3$ satisfy
$(-\tfrac12 I+\bm K_D^*)f=0$, and put $w=\bm S_D[f]|_D$.
By \eqref{eq:jump}, the interior traction of $w$ vanishes.
Green's identity in each ball therefore gives
\[
 0=\int_{D_l}\left[
 2\mu\left|e(w)-\tfrac13(\operatorname{div}w)I_3\right|^2
 +\left(\lambda+\tfrac{2\mu}{3}\right)
     |\operatorname{div}w|^2\right]dx,
 \qquad 1\le l\le4.
\]
The assumptions $\mu>0$ and $3\lambda+2\mu>0$ imply $e(w)=0$
in every $D_l$. Hence $w=u_{\bm c}$ for some
$\bm c\in\mathbb C^{24}$, with $u_{\bm c}$ defined in
\eqref{eq:u_c}. Continuity of the single-layer trace yields
\[
 \bm S_D f=\sum_{p=1}^{24}c_p\bm\alpha^p
 \quad\text{on }\partial D.
\]
The invertibility of $\bm S_D$ gives
$f=\sum_{p=1}^{24}c_p\bm\zeta^p$.

Conversely, fix $1\le p\le24$. By the definition of
$\bm\zeta^p$, the trace of $\bm S_D[\bm\zeta^p]$ equals
$\bm\alpha^p$ on $\partial D$. Uniqueness of the interior
Dirichlet problem gives $\bm S_D[\bm\zeta^p]=\bm\alpha^p$
in $D$. Since $\bm\alpha^p$ is rigid on every $D_l$,
its interior traction vanishes. Equation \eqref{eq:jump}
therefore gives
\[
\left(-\frac12 I+\bm K_D^*\right)\bm\zeta^p=0.
\]
Since $\partial D$ is smooth and
$\bm\alpha^p|_{\partial D}\in H^1(\partial D)^3$,
the regularity of the inverse of $\bm S_D$ gives
\[
\|\bm\zeta^p\|_{L^2(\partial D)^3}
\le C_\epsilon
\|\bm\alpha^p\|_{H^1(\partial D)^3}<\infty.
\]
Thus $\bm\zeta^p$ belongs to
$\ker_{L^2(\partial D)^3}(-\tfrac12 I+\bm K_D^*)$.
\end{proof}

Define the mass and stiffness matrices by
\begin{equation}\label{eq:UV}
 \mathbb U_{pq}=\int_D\bm\alpha^p\cdot\bm\alpha^q\,dx,\qquad
 \mathbb V_{pq}=-\int_{\partial D}\bm\zeta^p\cdot\bm\alpha^q\,dS .
\end{equation}
For a vector $x$, let $C(x)r=x\times r$. Moreover, we denote
\begin{equation}\label{eq:mjs}
 m=4\pi R^3/3,\qquad j=8\pi R^5/15=2mR^2/5,\qquad s_0=j/m.
\end{equation}

Orient the four nearest-neighbor edges cyclically and put
$\mathcal E=\{(1,2),(2,3),(3,4),(4,1)\}$.
For $e=(l,k)\in\mathcal E$, we define
\begin{equation}\label{eq:d_e}
 \bm n_e=\frac{\bm c^k-\bm c^l}{2a},\qquad
 \bm p_e=\frac{\bm c^l+\bm c^k}{2},\qquad
 \bm d_e=\bm b_l-\bm b_k+\bm p_e\times(\bm r_l-\bm r_k),\qquad
 W_e=\mu I_3+(\lambda+\mu)\bm n_e\bm n_e^\top.
\end{equation}
The quantities $\bm d_e$ depend linearly on the rigid-motion
coefficient vector $\bm c$, whereas $W_e$ is determined by the geometry
and the Lam\'e parameters.

\begin{lemma}\label{le:UV}
For every positive gap $\epsilon$, the matrices $\mathbb U$ and
$\mathbb V$ defined in \eqref{eq:UV} are real, symmetric, and
positive definite. The $6\times6$ blocks of $\mathbb U$ satisfy
\begin{equation}\label{eq:Ufull}
 \mathbb U_{lk}=0\quad(l\ne k),\qquad
 \mathbb U_{ll}=\begin{pmatrix}
 mI_3&m C(\bm c^l)\\
 m C(\bm c^l)^\top&j I_3+m C(\bm c^l)^\top C(\bm c^l)
 \end{pmatrix}.
\end{equation}
Moreover, there exist $\epsilon_0,C>0$, depending only on $R$ and background Lam\'e parameters, such that
\begin{equation}\label{eq:aVa}
 \left|\bm c^\top\mathbb V\bm c
 -\pi R\log(R/\epsilon)\sum_{e\in\mathcal E}
 \bm d_e^\top W_e\bm d_e\right|
 \le C\|\bm c\|^2,
 \qquad 0<\epsilon<\epsilon_0,
 \quad \bm c\in\mathbb R^{24}.
\end{equation}
\end{lemma}

\begin{proof}
Let $\Omega=\mathbb R^3\setminus\overline D,\ 
w_p=\bm S_D[\bm\zeta^p]\big|_{\Omega},
\ 1\le p\le24$.
By Lemma~\ref{le:kernel} and \eqref{eq:jump}, we have
\begin{equation}\label{eq:UVp02}
\mathcal L_{\lambda,\mu}w_p=0\ \text{in }\Omega,
\qquad
w_p\big|_{\partial D}=\bm\alpha^p,
\qquad
\partial_{\bm\nu}w_p\big|_+=\bm\zeta^p.
\end{equation}
By standard decay estimates for the static single-layer potential $w_p$, there exist constants $C_p>0$ and $R_p>0$ such that
\begin{equation}\label{eq:UVp03}
|w_p(x)|\le C_p|x|^{-1},
\qquad
|\nabla w_p(x)|\le C_p|x|^{-2},
\qquad \forall|x|\geq R_p.
\end{equation}
For $u,v\in H^1_{\mathrm{loc}}(\Omega)^3$ with
$\nabla u,\nabla v\in L^2(\Omega)^{3\times3}$, we define
\begin{equation}\label{eq:Vanother}
a_e(u,v)=\displaystyle \int_\Omega\left[
\lambda\operatorname{div}u\,\overline{\operatorname{div}v}
+2\mu\sum_{i,k=1}^3 e_{ik}(u)\overline{e_{ik}(v)}
\right]dx.
\end{equation}
For $L>0$ sufficiently large that
$\overline D\subset B(0,L):=\{x\in\mathbb R^3:|x|<L\}$, let
$\bm n(x)=x/L$ and
$\partial_{\bm n}w_p=(\mathbb C e(w_p))\bm n$ on $\partial B(0,L)$.
Integration by parts in
$\Omega\cap B(0,L)$ and using \eqref{eq:UVp02} and  \eqref{eq:UVp03}, we obtain  
\begin{equation}\label{eq:UVp04}
\begin{aligned}
a_e(w_p,w_q)
&=-\int_{\partial D}\bm\zeta^p\cdot\overline{\bm\alpha^q}\,dS
+\lim_{L\to\infty}\int_{\partial B(0,L)}
\partial_{\bm n}w_p\cdot\overline{w_q}\,dS\\
&=-\int_{\partial D}\bm\zeta^p\cdot\bm\alpha^q\,dS
=\mathbb V_{pq}.
\end{aligned}
\end{equation}
Since the static fundamental tensor and $\bm\alpha^p$
are real, the invertibility of $\bm S_D$ implies
$\overline{\bm\zeta^p}=\bm\zeta^p$.
Equations \eqref{eq:UV}, \eqref{eq:Vanother}, and
\eqref{eq:UVp04} therefore imply that
$\mathbb U$ and $\mathbb V$ are real and symmetric.

Fix $\bm c\in\mathbb R^{24}$ and set
\begin{equation}\label{eq:UVp06}
y=x-\bm c^l,
\qquad
\bm t_l=\bm b_l+C(\bm c^l)\bm r_l,
\qquad
u_{\bm c}(x)=\bm t_l+y\times\bm r_l
\quad {\text{ for } }x\in D_l.
\end{equation}
Direct integration over $D_l=B(\bm c^l,R)$ gives
\begin{equation}\label{eq:UVp07}
\int_{D_l}y_i\,dx=0,
\qquad
\int_{D_l}y_iy_k\,dx=\frac{mR^2}{5}\delta_{ik},
\qquad
\int_{D_l}|y|^2\,dx=\frac{3mR^2}{5}.
\end{equation}
Using
$|y\times\bm r_l|^2=|y|^2|\bm r_l|^2-(y\cdot\bm r_l)^2$
and \eqref{eq:UVp07}, we obtain
\begin{equation}\label{eq:int_uc}
\begin{aligned}
\int_{D_l}|\bm b_l+x\times\bm r_l|^2\,dx
&=\int_{D_l}|\bm t_l+y\times\bm r_l|^2\,dx\\
&=m|\bm t_l|^2+
\left(\frac{3mR^2}{5}-\frac{mR^2}{5}\right)|\bm r_l|^2\\
&=m|\bm t_l|^2+j|\bm r_l|^2.
\end{aligned}
\end{equation}
By  \eqref{eq:u_c},  \eqref{eq:UV} and \eqref{eq:int_uc}, there is
\begin{equation}\label{eq:UVp08}
\bm c^\top\mathbb U\bm c
=\sum_{l=1}^4\left[m|\bm b_l+C(\bm c^l)\bm r_l|^2
+j|\bm r_l|^2\right].
\end{equation}
Since $m>0$ and $j>0$, the right-hand side of
\eqref{eq:UVp08} is zero only when
$\bm r_l=\bm b_l=0$ for every $l$.
Expanding \eqref{eq:UVp08} and using the disjoint supports
in \eqref{eq:span_U} proves \eqref{eq:Ufull}.

Now, let $w_{\bm c}=\sum_{p=1}^{24}c_pw_p$. Green's identity and \eqref{eq:UVp04} give
\begin{equation}\label{eq:UVp10}
\begin{aligned}
\bm c^\top\mathbb V\bm c
&=a_e(w_{\bm c},w_{\bm c})\\
&=\int_\Omega\left[
2\mu\left|e(w_{\bm c})-
\frac{\operatorname{div}w_{\bm c}}{3}I_3\right|^2
+\left(\lambda+\frac{2\mu}{3}\right)
|\operatorname{div}w_{\bm c}|^2\right]dx.
\end{aligned}
\end{equation}
If $\bm c^\top\mathbb V\bm c=0$, then
 $e(w_{\bm c})=0$ in $\Omega$. Consequently,
\[
\partial_i\partial_j(w_{\bm c})_k
=\partial_i e_{jk}(w_{\bm c})
+\partial_j e_{ik}(w_{\bm c})
-\partial_k e_{ij}(w_{\bm c})=0,
\qquad 1\le i,j,k\le3.
\]
Since $\Omega$ is connected, $w_{\bm c}$ is affine.
The decay estimate \eqref{eq:UVp03} therefore gives
$w_{\bm c}=0$ in $\Omega$. That is, $\bm b_l+x\times\bm r_l=0,\  x\in\partial D_l,\ 1\le l\le4$.
Evaluating this equality at
$x=\bm c^l+R\bm e_i$ and $x=\bm c^l-R\bm e_i$
yields
\[
2R\bm e_i\times\bm r_l=0,
\qquad 1\le i\le3,\quad 1\le l\le4.
\]
Thus $\bm r_l=0$ and $\bm b_l=0$ for every $l$.
Hence $\bm c^\top\mathbb V\bm c>0$ for every
nonzero $\bm c\in\mathbb R^{24}$.

Fix $r_0\in(0,R/4)$ independently of $\epsilon$.
For $e=(l,k)\in\mathcal E$, we define
\begin{equation}\label{eq:UVp15}
\begin{gathered}
h(r)=2a-2\sqrt{R^2-r^2},
\qquad
N_e=\left\{\bm p_e+y+s\bm n_e\ \middle|\
y\cdot\bm n_e=0,\ |y|<r_0,\
-\frac{h(|y|)}{2}<s<\frac{h(|y|)}{2}\right\}.
\end{gathered}
\end{equation}
It is easy to see that
\begin{equation}\label{eq:UVp15s}
\begin{gathered}
h(r)=\epsilon+\frac{r^2}{R}+O(r^4/R^3),
\qquad
h(r)\ge\epsilon+\frac{r^2}{R},
\qquad
|h'(r)|\le Cr
\quad  {\text{ for }}0\le r\le r_0.
\end{gathered}
\end{equation}
The sets $N_e$ in \eqref{eq:UVp15} do not intersect
for sufficiently small $\epsilon$.
For $y\cdot\bm n_e=0$ and $|y|<r_0$, we define
\begin{equation}\label{eq:UVp16}
\begin{aligned}
x_\pm(y)&=\bm p_e+y\pm\frac{h(|y|)}{2}\bm n_e,\\
g_-(y)&=\bm b_l+x_-(y)\times\bm r_l,\\
g_+(y)&=\bm b_k+x_+(y)\times\bm r_k,\\
v_e(y,s)&=\left(\frac12-\frac{s}{h(|y|)}\right)g_-(y)
+\left(\frac12+\frac{s}{h(|y|)}\right)g_+(y).
\end{aligned}
\end{equation}
Then \eqref{eq:UVp16} gives
$v_e(y,-h(|y|)/2)=g_-(y)$ and
$v_e(y,h(|y|)/2)=g_+(y)$.
Choose $\chi\in C_c^\infty([0,r_0))$ with
$\chi=1$ on $[0,r_0/2]$ and $0\le\chi\le1$.
For each $l$, choose $\vartheta_l\in C_c^\infty(\mathbb R^3)$
which equals 1 on $\partial D_l$ whenever the corresponding
coordinate satisfies $|y|\ge r_0/2$ and vanishes whenever
$|y|\le r_0/4$ at an adjacent gap. Since the corresponding portions of the four spheres are
separated by a positive distance independent of $\epsilon$,
the functions $\vartheta_l$ can be chosen with pairwise
disjoint supports such that
\[
\|\vartheta_l\|_{W^{1,\infty}(\mathbb R^3)}
\le C,
\qquad 1\le l\le4,
\]
where $C$ is independent of $\epsilon$.
Further, we define
\begin{equation}\label{eq:UVp17}
\begin{aligned}
v_0(x)&=\sum_{l=1}^4\vartheta_l(x)
\bigl(\bm b_l+x\times\bm r_l\bigr),\\
v(x)&=\chi(|y|)v_e(y,s)
+\bigl(1-\chi(|y|)\bigr)v_0(x)
\quad {\text{ for }}x\in N_e,\\
v(x)&=v_0(x)
\quad {\text{ for }} x\in\Omega\setminus\bigcup_{e\in\mathcal E}N_e.
\end{aligned}
\end{equation}
The functions in \eqref{eq:UVp17} can be taken supported
inside a ball whose radius is independent of $\epsilon$.
They satisfy
\begin{equation}\label{eq:UVp18}
\|v_0\|_{W^{1,\infty}(\Omega)}\le C\|\bm c\|,
\qquad
v\big|_{\partial D}=u_{\bm c}\big|_{\partial D}.
\end{equation}
Equations \eqref{eq:d_e} and \eqref{eq:UVp16} give
\begin{equation}\label{eq:UVp19}
\begin{aligned}
g_+(y)-g_-(y)
={}&-\bm d_e+y\times(\bm r_k-\bm r_l)\\
&+\frac{h(|y|)}{2}\bm n_e\times(\bm r_k+\bm r_l).
\end{aligned}
\end{equation}
Additionally, we denote
\begin{equation}\label{eq:UVp20}
q(y)=\frac{\chi(|y|)}{h(|y|)},
\qquad
E_e=\nabla v+q\bm d_e\otimes\bm n_e
\quad\text{in }N_e.
\end{equation}
Differentiating \eqref{eq:UVp16} and \eqref{eq:UVp17},
then applying \eqref{eq:UVp15}, \eqref{eq:UVp18}, and
\eqref{eq:UVp19}, one has
\begin{equation}\label{eq:UVp21}
|E_e|\le C\|\bm c\|
\left(1+\frac{|y|}{h(|y|)}\right).
\end{equation}
Integrating first in $s$ and then in polar coordinates in the
plane $y\cdot\bm n_e=0$, we obtain
\begin{equation}\label{eq:UVp22}
\begin{aligned}
\int_{N_e}|E_e|^2\,dx
&\le C\|\bm c\|^2\int_0^{r_0}
\left(rh(r)+r^2+\frac{r^3}{h(r)}\right)dr
\le C\|\bm c\|^2,\\
\int_{N_e}|q|\,|\bm d_e|\,|E_e|\,dx
&\le C\|\bm c\|^2\int_0^{r_0}
\left(r+\frac{r^2}{h(r)}\right)dr
\le C\|\bm c\|^2.
\end{aligned}
\end{equation}
By \eqref{eq:UVp20}, for $x\in N_e$ one has
\[
\begin{aligned}
\operatorname{div}v
&=-q\bm d_e\cdot\bm n_e+\operatorname{tr}E_e,\\
e(v)
&=-\frac q2\bigl(\bm d_e\otimes\bm n_e
+\bm n_e\otimes\bm d_e\bigr)
+\frac12(E_e+E_e^\top).
\end{aligned}
\]
Since $|\bm n_e|=1$, the identity
\[
\bigl|\bm d_e\otimes\bm n_e+
\bm n_e\otimes\bm d_e\bigr|^2
=2|\bm d_e|^2+2(\bm d_e\cdot\bm n_e)^2
\]
and the definition of $W_e$ in \eqref{eq:d_e} give 
\begin{equation}\label{eq:UVp23}
\begin{aligned}
&\lambda|\operatorname{div}v|^2+2\mu|e(v)|^2\\
&=\lambda\left(-q\bm d_e\cdot\bm n_e
+\operatorname{tr}E_e\right)^2
+\frac\mu2\left|
-q(\bm d_e\otimes\bm n_e+\bm n_e\otimes\bm d_e)
+E_e+E_e^\top\right|^2\\
&=q^2\bm d_e^\top W_e\bm d_e
-2\lambda q(\bm d_e\cdot\bm n_e)\operatorname{tr}E_e\\
&\quad-2\mu q\sum_{i,k=1}^3
\bigl[(\bm d_e)_i(\bm n_e)_k
+(\bm n_e)_i(\bm d_e)_k\bigr](E_e)_{ik}\\
&\quad+\lambda|\operatorname{tr}E_e|^2
+\frac\mu2|E_e+E_e^\top|^2, \ \text{ for }x\in N_e.
\end{aligned}
\end{equation}
The last four terms in \eqref{eq:UVp23} satisfy
\[
\begin{aligned}
&\left|\lambda|\operatorname{div}v|^2
+2\mu|e(v)|^2-q^2\bm d_e^\top W_e\bm d_e\right|\\
&\qquad\le C\left(
|q|\,|\bm d_e|\,|E_e|+|E_e|^2\right).
\end{aligned}
\]
Integrating this inequality over $N_e$ and using
\eqref{eq:UVp22} yields
\[
\begin{aligned}
&\left|\int_{N_e}\left[
\lambda|\operatorname{div}v|^2+2\mu|e(v)|^2\right]dx
-\bm d_e^\top W_e\bm d_e\int_{N_e}q^2\,dx\right|\\
&\qquad\le C\int_{N_e}
\left(|q|\,|\bm d_e|\,|E_e|+|E_e|^2\right)dx
\le C\|\bm c\|^2.
\end{aligned}
\]
Using the definition of $q$ in \eqref{eq:UVp20}, one has
\[
\begin{aligned}
\int_{N_e}q^2\,dx
&=\int_{|y|<r_0}
\int_{-h(|y|)/2}^{h(|y|)/2}
\frac{\chi(|y|)^2}{h(|y|)^2}\,ds\,dy\\
&=\int_{|y|<r_0}\frac{\chi(|y|)^2}{h(|y|)}\,dy.
\end{aligned}
\]
The functions $v_0$ and $v$ defined in \eqref{eq:UVp17}
satisfy
\[
\operatorname{supp}v_0\cup\operatorname{supp}v
\subset B(0,L_0)
\]
for some $L_0>0$ independent of $\epsilon$. By \eqref{eq:UVp18} and
$|\operatorname{div}v_0|^2\le3|\nabla v_0|^2$, one has
\[
\begin{aligned}
&\left|\int_{\Omega\setminus\bigcup_{e\in\mathcal E}N_e}
\left[\lambda|\operatorname{div}v|^2
+2\mu|e(v)|^2\right]dx\right|\\
&\qquad\le (3|\lambda|+2\mu)
\int_{\operatorname{supp}v_0}|\nabla v_0|^2\,dx
\le C\|\bm c\|^2.
\end{aligned}
\]
Summing the estimates over the disjoint sets $N_e$ and $\Omega\setminus\bigcup_{e\in\mathcal E}N_e$, we obtain
\begin{equation}\label{eq:UVp24}
\begin{aligned}
a_e(v,v)
&=\sum_{e\in\mathcal E}\bm d_e^\top W_e\bm d_e
\int_{|y|<r_0}\frac{\chi(|y|)^2}{h(|y|)}\,dy
+O(\|\bm c\|^2).
\end{aligned}
\end{equation}
By \eqref{eq:UVp15},
\[
\left|\frac{1}{h(r)}-\frac{1}{\epsilon+r^2/R}\right|
\le C\frac{r^4/R^3}{(\epsilon+r^2/R)^2}\le C,
\qquad 0\le r\le r_0.
\]
Since $\chi=1$ on $[0,r_0/2]$ and $h(r)\ge r_0^2/(4R)$
for $r_0/2\le r\le r_0$, integration in polar coordinates gives
\begin{equation}\label{eq:UVp25}
\begin{aligned}
\int_{|y|<r_0}\frac{\chi(|y|)^2}{h(|y|)}\,dy
&=2\pi\int_0^{r_0/2}\frac{r}{\epsilon+r^2/R}\,dr+O(1)\\
&=\pi R\log\left(1+\frac{r_0^2}{4R\epsilon}\right)+O(1)\\
&=\pi R\log(R/\epsilon)+O(1).
\end{aligned}
\end{equation}

By \eqref{eq:UVp02} and \eqref{eq:UVp18},
$(v-w_{\bm c})|_{\partial D}=0$.
Moreover, \eqref{eq:UVp17}, \eqref{eq:UVp21}, and
\eqref{eq:UVp22} imply $\nabla v\in L^2(\Omega)^{3\times3}$
and that $v$ has compact support.
For sufficiently large $L$, choose
$\chi_L\in C_c^\infty(\mathbb R^3)$ such that
$\chi_L=1$ in $B(0,L)$, $\chi_L=0$ outside
$B(0,2L)$, and $|\nabla\chi_L|\le C/L$.
By \eqref{eq:UVp03},
\[
\|\nabla[(1-\chi_L)(v-w_{\bm c})]\|_{L^2(\Omega)}
\le C_\epsilon L^{-1/2}\longrightarrow0.
\]
Since $\chi_L(v-w_{\bm c})$ has compact support and
zero trace on $\partial D$, it belongs to
$H_0^1(\Omega)^3$ for each fixed $\epsilon>0$.
The density of $C_c^\infty(\Omega)^3$ in
$H_0^1(\Omega)^3$ therefore shows that
$v-w_{\bm c}$ can be approximated by functions in
$C_c^\infty(\Omega)^3$ in the norm
$\|\nabla\cdot\|_{L^2(\Omega)}$. The preceding estimate and
$\mathcal L_{\lambda,\mu}w_{\bm c}=0$ in \eqref{eq:UVp02}
therefore imply
\[
\begin{aligned}
|a_e(v,v-w_{\bm c})|
&\le C\|\bm c\|\|\nabla(v-w_{\bm c})\|_{L^2(\Omega)},\\
a_e(w_{\bm c},v-w_{\bm c})&=0.
\end{aligned}
\]
Further, we have
\[
\begin{aligned}
\mu\|\nabla(v-w_{\bm c})\|_{L^2(\Omega)}^2
&\le a_e(v-w_{\bm c},v-w_{\bm c})\\
&=a_e(v,v-w_{\bm c})\\
&\le C\|\bm c\|
\|\nabla(v-w_{\bm c})\|_{L^2(\Omega)}.
\end{aligned}
\]
It follows that
\begin{equation}\label{eq:UVp39}
0\le a_e(v,v)-\bm c^\top\mathbb V\bm c
=a_e(v-w_{\bm c},v-w_{\bm c})
\le C\|\bm c\|^2.
\end{equation}
Equations \eqref{eq:UVp24}, \eqref{eq:UVp25}, and
\eqref{eq:UVp39} prove \eqref{eq:aVa}.
\end{proof}

Put $L=\lambda+2\mu$. For $\eta\in\{+1,-1\}$, we define
\begingroup
\setlength{\arraycolsep}{2.6pt}
\[
\begin{aligned}
H_\eta&=
\begin{pmatrix}
L&0&0&0&0&\eta aL\\
0&\mu&0&0&0&0\\
0&0&\mu&-\eta a\mu&0&0\\
0&0&-\eta a\mu&a^2\mu&0&0\\
0&0&0&0&0&0\\
\eta aL&0&0&0&0&a^2L
\end{pmatrix},\\[4pt]
J_\eta&=
\begin{pmatrix}
\mu&0&0&0&0&0\\
0&L&0&0&0&-\eta aL\\
0&0&\mu&0&\eta a\mu&0\\
0&0&0&0&0&0\\
0&0&\eta a\mu&0&a^2\mu&0\\
0&-\eta aL&0&0&0&a^2L
\end{pmatrix}.
\end{aligned}
\]
\endgroup
Using \eqref{eq:d_e} and the ordering of the coefficients
in \eqref{eq:u_c}, we obtain
\begin{equation}\label{eq:mathcalG}
\mathcal G=
\begin{pmatrix}
H_{+1}+J_{-1}&-H_{+1}&0&-J_{-1}\\
-H_{+1}&H_{+1}+J_{+1}&-J_{+1}&0\\
0&-J_{+1}&H_{-1}+J_{+1}&-H_{-1}\\
-J_{-1}&0&-H_{-1}&H_{-1}+J_{-1}
\end{pmatrix},
\qquad
\bm c^\top\mathcal G\bm c
=\sum_{e\in\mathcal E}\bm d_e^\top W_e\bm d_e.
\end{equation}
Consequently, \eqref{eq:aVa} gives
\begin{equation}\label{eq:VGfin}
\left\|\mathbb V-\pi R\log(R/\epsilon)\mathcal G\right\|
\le C,\qquad 0<\epsilon<\epsilon_0.
\end{equation}


\section{Subwavelength resonant frequencies and modes}\label{sec4}\label{sec:symmetry}

Equation \eqref{eq:aVa} determines the dependence of
$\mathbb V$ on the separation of the inclusions.
We first establish the existence and number of
subwavelength resonances of \eqref{eq:elas_system}.
We then determine their leading frequencies at
each fixed positive gap by solving the generalized
eigenvalue problem associated with
$\mathbb V$ and $\mathbb U$.
Finally, we use the symmetries of the configuration
to classify the $24$ quasistatic frequencies and
their corresponding eigenvectors.

\begin{theorem}[Number of subwavelength resonances]\label{thm:frequency-count}
Fix $R$, $\lambda$, $\mu$, $\rho$, and $\tau_{\ast}$.
Set $\ell_\epsilon=1+\log(R/\epsilon)$. There exist constants
$r_0,c,C>0$, independent of $\epsilon$, $\delta$, and $\sigma$,
such that, for sufficiently small $\epsilon/R$ and
$\sigma\ell_\epsilon$, the system \eqref{eq:elas_system} has exactly
$24$ resonances in
$\{\omega\in\mathbb C:\operatorname{Re}\omega>0,
|\omega|<r_0\}$, counted with algebraic multiplicity. They satisfy
\begin{equation}\label{eq:uniform-frequency-window}
 c\sqrt\sigma\le|\omega|\le C\sqrt{\sigma\ell_\epsilon},
 \qquad \operatorname{Im}\omega<0.
\end{equation}
For each fixed $\epsilon>0$, let
$0<g_1\le\cdots\le g_{24}$ be the roots, counted
with multiplicity, of
\[
\det(\mathbb V-g\mathbb U)=0.
\]
The resonances with positive real part can be numbered
so that
\begin{equation}\label{eq:fixed-gap-frequency}
 \omega_j=\sqrt{\frac{\sigma g_j}{\rho}}+O_\epsilon(\sigma),
 \qquad 1\le j\le24,\qquad\sigma\to0.
\end{equation}
\end{theorem}

\begin{proof}
By \eqref{eq:contrast}, $\delta=\tau^2\sigma\le\tau_*^2\sigma$.
Hence $\delta\le1$ when $\sigma\ell_\epsilon$ is sufficiently small.
Choose a ball $B$ containing $\overline D$ such that
$\operatorname{dist}(\partial B,D)\ge d_0>0$ uniformly for small
$\epsilon$. The ball $B$ and $d_0$ are fixed.
Let $\bm n$ be the outward normal to $\partial B$.
For $x\in\partial B$, define
\[
\begin{aligned}
\bm S_{\partial B}^{\omega}[f](x)
&=\int_{\partial B}\bm\Gamma^\omega(x-y)f(y)\,dS_y,\\
\bm K_{\partial B}^{\omega,*}[f](x)
&=\operatorname{p.v.}\int_{\partial B}
\bigl(\partial_{\bm n(x)}^{\,x}\bm\Gamma^\omega(x-y)\bigr)
 f(y)\,dS_y.
\end{aligned}
\]
The operator $\bm S_{\partial B}^0:H^{-1/2}(\partial B)^3
\to H^{1/2}(\partial B)^3$ is invertible
\cite{Ammarietal0,DahlbergKenigVerchota}.
In \eqref{eq:funda_sol}, the apparent singularity at $\omega=0$
is removable, since
\[
\frac{e^{\mathrm i\omega r/c_p}-e^{\mathrm i\omega r/c_s}}{r}
=\mathrm i\omega(c_p^{-1}-c_s^{-1})
-\frac{\omega^2r}{2}(c_p^{-2}-c_s^{-2})
+O(\omega^3r^2),
\]
and the second derivatives of the first term vanish.
Expanding \eqref{eq:funda_sol} at $\omega=0$ gives
\[
\Gamma^\omega(x)-\Gamma^0(x)
=-\frac{\ii\omega}{12\pi\rho}
(2c_s^{-3}+c_p^{-3})I_3
+O(\omega^2|x|),
\qquad 0<|x|\le\operatorname{diam}(B).
\]
The constant matrix in this expansion has zero
conormal derivative. Consequently,
\[
\partial_{\bm n(x)}
\bigl(\Gamma^\omega(x-y)-\Gamma^0(x-y)\bigr)
=O(\omega^2),
\qquad x,y\in\partial B,\quad x\ne y.
\]
Differentiating the expansion of $\Gamma^\omega-\Gamma^0$
with respect to the spatial variables gives, for
$x,y\in\partial B$, $x\ne y$,
\[
\begin{aligned}
|\Gamma^\omega(x-y)-\Gamma^0(x-y)|
&\le C|\omega|,\\
|\nabla_x(\Gamma^\omega-\Gamma^0)(x-y)|
+|\nabla_y(\Gamma^\omega-\Gamma^0)(x-y)|
&\le C|\omega|^2,\\
|\partial_{\bm n(x)}
(\Gamma^\omega-\Gamma^0)(x-y)|
&\le C|\omega|^2,\\
|\nabla_{\partial B,x}\partial_{\bm n(x)}
(\Gamma^\omega-\Gamma^0)(x-y)|
&\quad+
|\nabla_{\partial B,y}\partial_{\bm n(x)}
(\Gamma^\omega-\Gamma^0)(x-y)|\\
&\le \frac{C|\omega|^2}{|x-y|}.
\end{aligned}
\]
Since $\partial B$ is a fixed smooth sphere,
\[
\sup_{x\in\partial B}
\int_{\partial B}\frac{1}{|x-y|}\,dS_y<\infty.
\]
Applying the Schur test\cite[Theorem 5.2]{HalmosSunder1978} to the integral kernels
and their tangential derivatives yields
\[
\begin{aligned}
\|\bm S_{\partial B}^{\omega}
-\bm S_{\partial B}^0\|
_{\mathcal L(L^2(\partial B)^3,H^1(\partial B)^3)}
&\le C|\omega|,\\
\|\bm K_{\partial B}^{\omega,*}
-\bm K_{\partial B}^{0,*}\|
_{\mathcal L(L^2(\partial B)^3,H^1(\partial B)^3)}
&\le C|\omega|^2.
\end{aligned}
\]
The preceding kernel estimates also give the same bounds
for the $L^2$-adjoints. By duality and Sobolev
interpolation, we obtain
\[
\begin{aligned}
&\|\bm S_{\partial B}^{\omega}
-\bm S_{\partial B}^0\|
_{\mathcal L(H^{-1/2}(\partial B)^3,
H^{1/2}(\partial B)^3)}
\le C|\omega|,\\
&\|\bm K_{\partial B}^{\omega,*}
-\bm K_{\partial B}^{0,*}\|
_{\mathcal L(H^{-1/2}(\partial B)^3)}
\le C|\omega|^2.
\end{aligned}
\]

For sufficiently small $|\omega|$,
\[
(\bm S_{\partial B}^{\omega})^{-1}
=\sum_{m=0}^\infty(-1)^m
\bigl[(\bm S_{\partial B}^0)^{-1}
(\bm S_{\partial B}^{\omega}-\bm S_{\partial B}^0)\bigr]^m
(\bm S_{\partial B}^0)^{-1},
\]
where the series converges in operator norm. By the traction
identity \eqref{eq:jump}, with $\partial D$ replaced by
$\partial B$, the outgoing solution outside $B$ with boundary
value $g$ has traction
\[
T(\omega)g
=\left(\tfrac12 I+\bm K_{\partial B}^{\omega,*}\right)
(\bm S_{\partial B}^{\omega})^{-1}g
\quad\text{on }\partial B.
\]
Consequently, $T(\omega)$ is holomorphic near $\omega=0$ and
\begin{equation}\label{eq:count-outer-estimate}
\|T(\omega)-T(0)\|
_{\mathcal L(H^{1/2}(\partial B)^3,H^{-1/2}(\partial B)^3)}
\le C|\omega|.
\end{equation}
All constants and the admissible frequency radius in
\eqref{eq:count-outer-estimate} are independent of $\epsilon$.

Let $\mathcal H=H^1(B;\mathbb C^3)$. For $G=D$ or
$G=B\setminus\overline D$, put
\[
a_G(u,v)=\int_G\mathbb C e(u):\overline{e(v)}\,dx.
\]
Define
\begin{equation}\label{eq:count-static-form}
\begin{aligned}
a_\delta(u,v)
&=a_{B\setminus\overline D}(u,v)+\delta^{-1}a_D(u,v)
-\langle T(0)(u|_{\partial B}),v|_{\partial B}\rangle,\\
\|u\|_\delta^2&=a_\delta(u,u).
\end{aligned}
\end{equation}
The inner products and dual pairings are linear in their first
argument and antilinear in their second.
For $u\in\mathcal H$, let $w$ solve
$\mathcal L_{\lambda,\mu}w=0$ in
$\mathbb R^3\setminus\overline B$, with
$w|_{\partial B}=u|_{\partial B}$ and $w(x)=O(|x|^{-1})$.
Integration by parts gives
\[
-\langle T(0)(u|_{\partial B}),u|_{\partial B}\rangle
=\int_{\mathbb R^3\setminus\overline B}
\mathbb C e(w):\overline{e(w)}\,dx.
\]
Extend $u$ to $\mathbb R^3$ by $w$ outside $B$ and denote
this extension by $\widetilde u$. 
For $\eta\in C_c^\infty(\mathbb R^3)^3$,
integration by parts gives
\[
2\|e(\eta)\|_{L^2(\mathbb R^3)}^2
=\|\nabla\eta\|_{L^2(\mathbb R^3)}^2
+\|\operatorname{div}\eta\|_{L^2(\mathbb R^3)}^2.
\]
By approximation, this identity also holds for
$\widetilde u$. Since $\lambda+\mu>0$,
\[
\begin{aligned}
&\int_{\mathbb R^3}
\mathbb C e(\widetilde u):
\overline{e(\widetilde u)}\,dx\\
&\quad=
\mu\|\nabla\widetilde u\|_{L^2(\mathbb R^3)}^2
+(\lambda+\mu)
\|\operatorname{div}\widetilde u\|_{L^2(\mathbb R^3)}^2\\
&\quad\ge
\mu\|\nabla\widetilde u\|_{L^2(\mathbb R^3)}^2.
\end{aligned}
\]
Moreover, by \eqref{eq:count-static-form} and the
exterior Green identity,
\[
\begin{aligned}
&a_\delta(u,u)
-\int_{\mathbb R^3}
\mathbb C e(\widetilde u):
\overline{e(\widetilde u)}\,dx\\
&\qquad=(\delta^{-1}-1)a_D(u,u)\ge0.
\end{aligned}
\]
The Sobolev and H\"older inequalities give
\[
\|u\|_{L^2(B)^3}
\le |B|^{1/3}\|\widetilde u\|_{L^6(\mathbb R^3)^3}
\le C\|\nabla\widetilde u\|_{L^2(\mathbb R^3)}.
\]
Thus
\begin{equation}\label{eq:count-energy-bound}
\|u\|_{H^1(B)^3}\le C\|u\|_\delta,
\qquad 0<\delta\le1.
\end{equation}
Since $|\operatorname{div}u|^2\le3|\nabla u|^2$
and $|e(u)|^2\le|\nabla u|^2$, by
\eqref{eq:count-static-form} and the boundedness of
$T(0):H^{1/2}(\partial B)^3\to H^{-1/2}(\partial B)^3$, we have
\[
\begin{aligned}
a_\delta(u,u)
&\le (3|\lambda|+2\mu)
\left(
\|\nabla u\|_{L^2(B\setminus\overline D)}^2
+\delta^{-1}\|\nabla u\|_{L^2(D)}^2
\right)\\
&\quad+C\|u|_{\partial B}\|_{H^{1/2}(\partial B)^3}^2\\
&\le C(1+\delta^{-1})\|u\|_{H^1(B)^3}^2.
\end{aligned}
\]
Consequently, for each fixed $\delta>0$,
\[
\|u\|_\delta\le C_\delta\|u\|_{H^1(B)^3}.
\]
Together with \eqref{eq:count-energy-bound}, this
shows that $a_\delta$ defines an inner product on
$\mathcal H$ whose induced norm is equivalent to
the $H^1(B)^3$ norm.

Let $\Pi u$ be the $L^2(D)^3$-orthogonal projection of
$u|_D$ onto the space $\mathcal U$ defined in \eqref{eq:u_c}.
So $\Pi$ is bounded on $H^1(D)^3$ and fixes every element
of $\mathcal U$. The bound is independent of $\epsilon$
because each $D_l$ is a ball of fixed radius.
Korn's inequality modulo rigid motions
\cite[Chapter~3, Sections~3.1--3.2]{AcostaDuran}
therefore gives
\[
\|u|_D-\Pi u\|_{H^1(D)^3}^2
\le C a_D(u,u).
\]
Moreover, the definition of $a_\delta$ and the
preceding exterior Green identity give
\[
\begin{aligned}
a_\delta(u,u)
={}&\delta^{-1}a_D(u,u)
+a_{B\setminus D}(u,u)\\
&+\int_{\mathbb R^3\setminus\overline B}
\mathbb C e(w):\overline{e(w)}\,dx\\
\ge{}&\delta^{-1}a_D(u,u).
\end{aligned}
\]
Consequently,
\begin{equation}\label{eq:count-korn-bound}
\|u|_D-\Pi u\|_{H^1(D)^3}^2
\le C a_D(u,u)
\le C\delta\|u\|_\delta^2.
\end{equation}
Define $J:\mathcal H\to\mathcal H$ by
\begin{equation}\label{eq:count-J}
a_\delta(Ju,v)=\frac\rho\sigma
(\Pi u,\Pi v)_{L^2(D)^3},\qquad u,v\in\mathcal H.
\end{equation}
By \eqref{eq:count-energy-bound}, the right-hand side of
\eqref{eq:count-J} is bounded in the norm $\|\cdot\|_\delta$.
Equation \eqref{eq:count-J} therefore defines a bounded
nonnegative self-adjoint operator. 
Since the four balls are disjoint, every
$u_{\bm c}\in\mathcal U$ defined in \eqref{eq:u_c}
admits an extension in $H^1(B;\mathbb C^3)$.
Thus $\operatorname{Ran}\Pi=\mathcal U$ and
$\operatorname{rank}\Pi=24$.
The identity
\[
a_\delta(Ju,u)
=\frac{\rho}{\sigma}\|\Pi u\|_{L^2(D)^3}^2
\]
implies $\ker J=\ker\Pi$, and hence
$\operatorname{rank}J=24$.
 Denote its positive
eigenvalues by $t_1\ge\cdots\ge t_{24}>0$, counted with
multiplicity. 
Since $\Pi$ is an $L^2(D)^3$-orthogonal projection, for $u\ne0$, we have
\[
\begin{aligned}
\frac{a_\delta(Ju,u)}{a_\delta(u,u)}
&=\frac{\rho\|\Pi u\|_{L^2(D)^3}^2}
{\sigma\|u\|_\delta^2}\\
&\le\frac{\rho\|u\|_{L^2(D)^3}^2}
{\sigma\|u\|_\delta^2}
\le\frac{C}{\sigma}.
\end{aligned}
\]
For $\bm c\in\mathbb C^{24}$, take
$u=u_{\bm c}$ in $D$ and
\[
u=w_{\bm c}
=\sum_{p=1}^{24}(\bm c)_p w^p
\quad\text{in }B\setminus\overline D.
\]
Since $u_{\bm c}$ is rigid in $D$, the definition of
$a_\delta$, the exterior Green identity,  \eqref{eq:d_e}, \eqref{eq:aVa} and
\eqref{eq:UVp08} give
\[
a_\delta(u,u)
=a_e(w_{\bm c},w_{\bm c})
=\bm c^*\mathbb V\bm c\le C\ell_\epsilon\|\bm c\|^2.
\]
Moreover, by direct integration over the four balls, we have
\[
\begin{aligned}
\|\Pi u\|_{L^2(D)^3}^2
&=\bm c^*\mathbb U\bm c\\
&=\sum_{l=1}^4
\left(
m|\bm b_l+\bm c^l\times\bm r_l|^2
+j|\bm r_l|^2
\right)\\
&\ge C\|\bm c\|^2.
\end{aligned}
\]
As $\bm c$ varies over $\mathbb C^{24}$, the
functions $u$ constructed above form a
$24$-dimensional subspace of $\mathcal H$.
By \eqref{eq:count-J} and the preceding estimates,
every nonzero $u$ in this subspace satisfies
\[
\frac{a_\delta(Ju,u)}{a_\delta(u,u)}
=\frac{\rho\|\Pi u\|_{L^2(D)^3}^2}
{\sigma a_\delta(u,u)}
\ge\frac{C}{\sigma\ell_\epsilon}.
\]
Moreover, the upper bound
\[
\frac{a_\delta(Ju,u)}{a_\delta(u,u)}
\le\frac{C}{\sigma}
\]
holds for every nonzero $u\in\mathcal H$.
Since $J$ is nonnegative, self-adjoint, and has
rank $24$, the min--max principle
\cite[Theorem~4.22, p.~93]{Borthwick2020} gives
\begin{equation}\label{eq:mass-eigenvalue-window}
\frac{c}{\sigma\ell_\epsilon}
\le t_j\le\frac{C}{\sigma},
\qquad 1\le j\le24.
\end{equation}

For sufficiently small $|\omega|$, define
$E(\omega):\mathcal H\to\mathcal H$ by
\begin{equation}\label{eq:count-E}
\begin{aligned}
a_\delta(E(\omega)u,v)
&=-\rho\omega^2(u,v)_{L^2(B\setminus\overline D)^3}\\
&\quad-\frac{\rho\omega^2}{\sigma}
(u|_D-\Pi u,v|_D-\Pi v)_{L^2(D)^3}\\
&\quad-\langle[T(\omega)-T(0)](u|_{\partial B}),
 v|_{\partial B}\rangle.
\end{aligned}
\end{equation}
The trace theorem, \eqref{eq:count-outer-estimate},
\eqref{eq:count-energy-bound}, and \eqref{eq:count-korn-bound}
imply
\[
\begin{aligned}
|a_\delta(E(\omega)u,v)|
&\le C\left(|\omega|^2+\frac\delta\sigma|\omega|^2
+|\omega|\right)\|u\|_\delta\|v\|_\delta\\
&\le C(|\omega|+|\omega|^2)\|u\|_\delta\|v\|_\delta.
\end{aligned}
\]
Consequently,
\begin{equation}\label{eq:count-E-bound}
\|E(\omega)\|_{\mathcal L(\mathcal H,\mathcal H)}
\le C(|\omega|+|\omega|^2),
\end{equation}
where the operator norm is induced by $\|\cdot\|_\delta$.
The map $\omega\mapsto E(\omega)$ is holomorphic. 


Let $u\in\mathcal H$ satisfy \eqref{eq:elas_system}
with $u^i=0$. Since $\tau^2=\delta/\sigma$,
integration by parts in $D$ and
$B\setminus\overline D$ gives, for $v\in\mathcal H$,
\[
\begin{aligned}
&\delta^{-1}a_D(u,v)
-\frac{\rho\omega^2}{\sigma}
(u|_D,v|_D)_{L^2(D)^3}\\
&\qquad=
\langle\delta^{-1}\partial_{\bm\nu}u_-,
v|_{\partial D}\rangle,\\[2mm]
&a_{B\setminus\overline D}(u,v)
-\rho\omega^2
(u,v)_{L^2(B\setminus\overline D)^3}\\
&\qquad=
\langle\partial_{\bm n}u_+,
v|_{\partial B}\rangle
-\langle\partial_{\bm\nu}u_+,
v|_{\partial D}\rangle,
\end{aligned}
\]
where the notation
$\langle f,g\rangle$ denotes the duality pairing
between $H^{-1/2}(\Gamma)^3$ and
$H^{1/2}(\Gamma)^3$, linear in $f$ and
antilinear in $g$. For sufficiently regular
functions, it equals
$\int_\Gamma f\cdot\overline g\,dS$.

By \eqref{eq:elas_system},
\[
\delta^{-1}\partial_{\bm\nu}u_-
=\partial_{\bm\nu}u_+
\quad\text{on }\partial D,
\qquad
\partial_{\bm n}u_+
=T(\omega)(u|_{\partial B})
\quad\text{on }\partial B.
\]
Adding the two identities yields
\[
\begin{aligned}
0={}&a_{B\setminus\overline D}(u,v)
+\delta^{-1}a_D(u,v)\\
&-\rho\omega^2
(u,v)_{L^2(B\setminus\overline D)^3}
-\frac{\rho\omega^2}{\sigma}
(u|_D,v|_D)_{L^2(D)^3}\\
&-\langle T(\omega)(u|_{\partial B}),
v|_{\partial B}\rangle.
\end{aligned}
\]
Using
\[
\begin{aligned}
a_\delta(u,v)
={}&a_{B\setminus\overline D}(u,v)
+\delta^{-1}a_D(u,v)\\
&-\langle T(0)(u|_{\partial B}),
v|_{\partial B}\rangle,
\end{aligned}
\]
we obtain
\begin{align}\label{eq:count-weak-www}
0={}&a_\delta(u,v)
-\rho\omega^2
(u,v)_{L^2(B\setminus\overline D)^3} \nonumber \\
&-\frac{\rho\omega^2}{\sigma}
(u|_D,v|_D)_{L^2(D)^3} \nonumber \\
&-\langle[T(\omega)-T(0)](u|_{\partial B}),
v|_{\partial B}\rangle,
\qquad v\in\mathcal H.
\end{align}
Recall $\Pi$ is the $L^2(D)^3$-orthogonal projection
onto $\mathcal U$ defined in \eqref{eq:u_c}, we have
\begin{align}\label{eq:count-weak-xxx}
(u|_D,v|_D)_{L^2(D)^3}
={}&(\Pi u,\Pi v)_{L^2(D)^3} \nonumber \\
&+(u|_D-\Pi u,v|_D-\Pi v)_{L^2(D)^3}.
\end{align}
Substituting \eqref{eq:count-weak-xxx} into \eqref{eq:count-weak-www}, and using
\eqref{eq:count-J} and the definition of
$E(\omega)$, we obtain
\[
a_\delta((I-\omega^2J+E(\omega))u,v)=0,
\qquad v\in\mathcal H.
\]
Since $a_\delta$ is an inner product on $\mathcal H$,
we obtain
\begin{equation}\label{eq:count-energy-pencil}
[I-\omega^2J+E(\omega)]u=0,
\qquad u\in\mathcal H.
\end{equation}

Let $v,\phi\in H_0^1(D_l)^3$,
$1\le l\le4$. Korn's and Poincar\'e's inequalities
imply
\[
\begin{aligned}
\int_{D_l}\mathbb C e(v):\overline{e(v)}\,dx
&\ge C\|v\|_{H^1(D_l)^3}^2,\\
|\rho\tau^2\omega^2(v,\phi)_{L^2(D_l)^3}|
&\le C|\omega|^2
\|v\|_{H^1(D_l)^3}
\|\phi\|_{H^1(D_l)^3}.
\end{aligned}
\]
For $v\in H^1(B\setminus\overline D)^3$ with
$v|_{\partial D}=0$, extending $v$ by zero to
$D$ and applying \eqref{eq:count-energy-bound}, we have
\[
\begin{aligned}
\|v\|_{H^1(B\setminus\overline D)^3}^2
\le C\bigl[&
a_{B\setminus\overline D}(v,v)\\
&-\langle T(0)(v|_{\partial B}),
v|_{\partial B}\rangle\bigr].
\end{aligned}
\]
Since $\operatorname{dist}(\partial B,D)\ge d_0>0$,
the trace theorem and
\eqref{eq:count-outer-estimate} give, for
$v,\phi\in H^1(B\setminus\overline D)^3$
with $v|_{\partial D}=\phi|_{\partial D}=0$,
\[
\begin{aligned}
&\Bigl|
\rho\omega^2(v,\phi)_{L^2(B\setminus\overline D)^3}
+\langle[T(\omega)-T(0)](v|_{\partial B}),
\phi|_{\partial B}\rangle
\Bigr|\\
&\qquad\le C(|\omega|+|\omega|^2)
\|v\|_{H^1(B\setminus\overline D)^3}
\|\phi\|_{H^1(B\setminus\overline D)^3}.
\end{aligned}
\]
For sufficiently small $|\omega|$, these
estimates and a Neumann series imply that
the operators associated with
\begin{equation}\label{eq:count-dirichlet-forms}
\begin{aligned}
(v,\phi)\longmapsto{}&
\int_{D_l}\mathbb C e(v):
\overline{e(\phi)}\,dx
-\rho\tau^2\omega^2(v,\phi)_{L^2(D_l)^3},\\
(v,\phi)\longmapsto{}&
a_{B\setminus\overline D}(v,\phi)
-\rho\omega^2(v,\phi)_{L^2(B\setminus\overline D)^3}\\
&-\langle T(\omega)(v|_{\partial B}),
\phi|_{\partial B}\rangle
\end{aligned}
\end{equation}
are invertible on the spaces with zero trace
on $\partial D_l$ and $\partial D$, respectively.
Since each $D_l$ is a ball of fixed radius $R$,
the constants in Korn's and Poincar\'e's inequalities
are independent of $\epsilon$. The estimate on
$B\setminus\overline D$ follows from
\eqref{eq:count-energy-bound} with a constant
independent of $\epsilon$, and
\eqref{eq:count-outer-estimate} is uniform because
$\partial B$ is fixed. Together with
$\tau\le\tau_*$, these estimates show that the
perturbations in \eqref{eq:count-dirichlet-forms}
can be made smaller than half the corresponding
coercivity constants by choosing $|\omega|$
sufficiently small, independently of
$\epsilon$ and $\tau$.

For $g\in H^{1/2}(\partial D)^3$, consider
\begin{equation}\label{eq:count-interior-dirichlet}
\begin{cases}
\mathcal L_{\lambda,\mu}u_-+\rho\tau^2\omega^2u_-=0
    &\text{in }D,\\
u_-|_{\partial D}=g,
\end{cases}
\end{equation}
and
\begin{equation}\label{eq:count-exterior-dirichlet}
\begin{cases}
\mathcal L_{\lambda,\mu}u_++\rho\omega^2u_+=0
    &\text{in }B\setminus\overline D,\\
u_+|_{\partial D}=g,\\
\partial_{\bm n}u_+=T(\omega)(u_+|_{\partial B})
    &\text{on }\partial B.
\end{cases}
\end{equation}
Choose functions $G_-\in H^1(D)^3$ and
$G_+\in H^1(B\setminus\overline D)^3$ whose traces satisfy
\[
G_-|_{\partial D}=G_+|_{\partial D}=g.
\]
For each fixed $\epsilon>0$, the trace theorem allows
these functions to be chosen linearly in $g$ and
independently of $\omega$, with
\[
\|G_-\|_{H^1(D)^3}
+\|G_+\|_{H^1(B\setminus\overline D)^3}
\le C_\epsilon\|g\|_{H^{1/2}(\partial D)^3}.
\]
Set $v_-=u_--G_-$ and $v_+=u_+-G_+$.
The boundary conditions in
\eqref{eq:count-interior-dirichlet} and
\eqref{eq:count-exterior-dirichlet} then give
\[
v_-|_{\partial D}=v_+|_{\partial D}=0.
\]
 Integration by parts
in \eqref{eq:count-interior-dirichlet} and
\eqref{eq:count-exterior-dirichlet} then gives
\begin{equation}\label{eq:count-dirichlet-lifting}
\begin{aligned}
a_D(v_-,\varphi)-\rho\tau^2\omega^2(v_-,\varphi)_{L^2(D)^3}
 &=-a_D(G_-,\varphi)
   +\rho\tau^2\omega^2(G_-,\varphi)_{L^2(D)^3},\\
&\hspace{-3cm}\varphi\in H_0^1(D)^3,\\[2mm]
a_{B\setminus\overline D}(v_+,\varphi)
 -\rho\omega^2(v_+,\varphi)_{L^2(B\setminus\overline D)^3}
 &-\langle T(\omega)(v_+|_{\partial B}),
                         \varphi|_{\partial B}\rangle\\
 &=-a_{B\setminus\overline D}(G_+,\varphi)
   +\rho\omega^2(G_+,\varphi)_{L^2(B\setminus\overline D)^3}\\
 &\quad+\langle T(\omega)(G_+|_{\partial B}),
                         \varphi|_{\partial B}\rangle,\\
&\hspace{-3cm}\varphi\in H^1(B\setminus\overline D)^3,
             \quad\varphi|_{\partial D}=0.
\end{aligned}
\end{equation}
By \eqref{eq:count-dirichlet-forms}, the left-hand
sides of the two equations in
\eqref{eq:count-dirichlet-lifting} define invertible
maps on $H_0^1(D)^3$ and
\[
\{v\in H^1(B\setminus\overline D)^3:
v|_{\partial D}=0\},
\]
respectively, for sufficiently small $|\omega|$.
Since $G_-$ and $G_+$ are prescribed, the right-hand
sides of \eqref{eq:count-dirichlet-lifting} are bounded
antilinear functionals of $\varphi$.
Consequently, \eqref{eq:count-dirichlet-lifting}
uniquely determines $v_-$ and $v_+$.
The maps defined by the left-hand sides of
\eqref{eq:count-dirichlet-lifting} depend holomorphically
on $\omega$, since $T(\omega)$ is holomorphic and
the remaining frequency dependence is polynomial
in $\omega$. By \eqref{eq:count-dirichlet-forms},
the inverses of these maps are given by Neumann
series converging locally uniformly in $\omega$.
Since $G_-$ and $G_+$ are independent of $\omega$,
the right-hand sides of
\eqref{eq:count-dirichlet-lifting} are also
holomorphic in $\omega$. Consequently, the unique
solutions $v_-$ and $v_+$, and hence the solutions
$u_-$ and $u_+$ of
\eqref{eq:count-interior-dirichlet} and
\eqref{eq:count-exterior-dirichlet}, depend linearly
on $g$ and holomorphically on $\omega$.
Although the choices of $G_-$ and $G_+$ may depend
on $\epsilon$, the admissible bound on $|\omega|$
for invertibility is independent of $\epsilon$
and $\tau\le\tau_*$, as established after
\eqref{eq:count-dirichlet-forms}.

The estimates in \eqref{eq:count-dirichlet-forms} also apply
when the frequency in both regions is $\kappa$.
Since $|\tau\omega|\le\tau_*|\omega|$, decreasing the
frequency radius if necessary gives uniqueness at both
$\kappa=\omega$ and $\kappa=\tau\omega$, uniformly in
$\epsilon$ and $\tau\le\tau_*$.
For each fixed $\epsilon>0$, \eqref{eq:funda_sol} implies that
$\bm S_D^\kappa-\bm S_D^0$ is compact from
$H^{-1/2}(\partial D)^3$ to $H^{1/2}(\partial D)^3$.
If $\bm S_D^\kappa f=0$ on $\partial D$, uniqueness in
\eqref{eq:count-interior-dirichlet} and
\eqref{eq:count-exterior-dirichlet}, with $\tau\omega$
and $\omega$, respectively, replaced by $\kappa$, gives
$\bm S_D^\kappa[f]=0$ on both sides of $\partial D$.
Equation \eqref{eq:jump} therefore gives
\[
f=\partial_{\bm\nu}\bm S_D^\kappa[f]\big|_+
  -\partial_{\bm\nu}\bm S_D^\kappa[f]\big|_-=0.
\]
Since $\bm S_D^0$ is invertible, compactness of
$\bm S_D^\kappa-\bm S_D^0$ now gives invertibility of
$\bm S_D^\kappa$. The inverses of $\bm S_D^{\tau\omega}$
and $\bm S_D^\omega$ are holomorphic in this frequency disk.

For the solutions of \eqref{eq:count-interior-dirichlet}
and \eqref{eq:count-exterior-dirichlet}, define
\begin{equation}\label{eq:count-traction-maps}
\begin{aligned}
\Lambda_i(\tau\omega)g
 &=\partial_{\bm\nu}u_-
   =\left(-\tfrac12I+\bm K_D^{\tau\omega,*}\right)
      (\bm S_D^{\tau\omega})^{-1}g,\\
\Lambda_e(\omega)g
 &=\partial_{\bm\nu}u_+
   =\left(\tfrac12I+\bm K_D^{\omega,*}\right)
      (\bm S_D^\omega)^{-1}g.
\end{aligned}
\end{equation}
Both operators map $H^{1/2}(\partial D)^3$ to
$H^{-1/2}(\partial D)^3$, with $\bm\nu$ directed out of $D$.
The condition $\partial_{\bm\nu}u_-=
\delta\partial_{\bm\nu}u_+$ in \eqref{eq:elas_system} is
therefore equivalent to
\begin{equation}\label{eq:count-boundary-equation}
[\Lambda_i(\tau\omega)-\delta\Lambda_e(\omega)]g=0.
\end{equation}
Direct multiplication in \eqref{eq:A_F}, using
\eqref{eq:count-traction-maps}, we have
\begin{equation}\label{eq:count-layer-factorization}
\begin{aligned}
&\begin{pmatrix}
 I&0\\ -\delta\Lambda_e(\omega)&I
 \end{pmatrix}
 \mathcal A(\omega)
 \begin{pmatrix}
 0&(\bm S_D^{\tau\omega})^{-1}\\
 -(\bm S_D^\omega)^{-1}&(\bm S_D^\omega)^{-1}
 \end{pmatrix}\\
&\qquad=
 \begin{pmatrix}
 I&0\\
 0&\Lambda_i(\tau\omega)-\delta\Lambda_e(\omega)
 \end{pmatrix}.
\end{aligned}
\end{equation}
The factors multiplying $\mathcal A(\omega)$ in
\eqref{eq:count-layer-factorization} have holomorphic inverses.

With the help of \eqref{eq:count-interior-dirichlet} and
\eqref{eq:count-exterior-dirichlet}, we define
\begin{equation}\label{eq:count-glued-solution}
u_g(\omega)=
\begin{cases}
u_-&\text{in }D,\\
u_+&\text{in }B\setminus\overline D.
\end{cases}
\end{equation}
The equality of the traces gives $u_g(\omega)\in\mathcal H$.
Equations \eqref{eq:count-static-form}, \eqref{eq:count-J},
and \eqref{eq:count-E}, followed by integration by parts
using \eqref{eq:count-interior-dirichlet} and
\eqref{eq:count-exterior-dirichlet}, give
\begin{equation}\label{eq:count-glued-identity}
\begin{aligned}
a_\delta\bigl([I-\omega^2J+E(\omega)]u_g(\omega),v\bigr)
 &=\delta^{-1}\langle
       \partial_{\bm\nu}u_--\delta\partial_{\bm\nu}u_+,
       v|_{\partial D}\rangle\\
 &=\delta^{-1}\langle
       [\Lambda_i(\tau\omega)-\delta\Lambda_e(\omega)]g,
       v|_{\partial D}\rangle,
 \qquad v\in\mathcal H.
\end{aligned}
\end{equation}
For any $u\in\mathcal H$, set $g=u|_{\partial D}$.
Then $u-u_g(\omega)$ has zero trace on $\partial D$.
For $v\in\mathcal H$ with $v|_{\partial D}=0$,
\eqref{eq:count-glued-identity} gives
\[
\begin{aligned}
&a_\delta\bigl(
 [I-\omega^2J+E(\omega)](u-u_g(\omega)),v\bigr)\\
&\qquad=a_\delta\bigl([I-\omega^2J+E(\omega)]u,v\bigr).
\end{aligned}
\]
Applying the inverses in \eqref{eq:count-dirichlet-forms}
therefore yields
\begin{equation}\label{eq:count-zero-trace-estimate}
\|u-u_g(\omega)\|_\delta
 \le C\|[I-\omega^2J+E(\omega)]u\|_\delta.
\end{equation}
Here the parameters $\epsilon,\delta,\sigma$ are fixed and
$C$ is locally uniform in $\omega$.
Using a bounded extension of an arbitrary boundary trace as
$v$ in \eqref{eq:count-glued-identity}, and then applying
\eqref{eq:count-zero-trace-estimate}, we have
\[
\|[\Lambda_i(\tau\omega)-\delta\Lambda_e(\omega)]g
      \|_{H^{-1/2}(\partial D)^3}
 \le C\|[I-\omega^2J+E(\omega)]u\|_\delta.
\]
Conversely, \eqref{eq:count-glued-identity} gives
\[
\begin{aligned}
\|[I-\omega^2J+E(\omega)]u\|_\delta
\le C\bigl(&\|u-u_g(\omega)\|_\delta\\
 &+\|[\Lambda_i(\tau\omega)-\delta\Lambda_e(\omega)]g
              \|_{H^{-1/2}(\partial D)^3}\bigr).
\end{aligned}
\]
Fix $\omega_0\in\mathbb C$ with $|\omega_0|$
sufficiently small that
\eqref{eq:count-interior-dirichlet} and
\eqref{eq:count-exterior-dirichlet} are uniquely
solvable in a neighborhood of $\omega_0$.
Let $\omega\mapsto u(\omega)\in\mathcal H$
be holomorphic in this neighborhood, and set
$g(\omega)=u(\omega)|_{\partial D}$.
For every integer $k\ge1$, the estimate
\[
[I-\omega^2J+E(\omega)]u(\omega)
=O(|\omega-\omega_0|^k)
\]
holds if and only if both estimates
\begin{equation}\label{eq:count-root-orders}
\begin{aligned}
u(\omega)-u_{g(\omega)}(\omega)
&=O(|\omega-\omega_0|^k),\\
[\Lambda_i(\tau\omega)-\delta\Lambda_e(\omega)]g(\omega)
&=O(|\omega-\omega_0|^k)
\end{aligned}
\end{equation}
hold as $\omega\to\omega_0$. The remainders are measured in $\mathcal H$ for the fields
and in $H^{-1/2}(\partial D)^3$ for the boundary expression.
For $k=1$, \eqref{eq:count-root-orders} identifies the
nonzero solutions of \eqref{eq:count-energy-pencil} with
those of \eqref{eq:count-boundary-equation}. For such solutions,
$u(\omega_0)\ne0$ if and only if $g(\omega_0)\ne0$.
For arbitrary $k$, it preserves the possible orders of
vanishing for each nonzero initial value. By the definition
of algebraic multiplicity for holomorphic operator functions
\cite[Section~3]{LZ}, \eqref{eq:count-energy-pencil} and
\eqref{eq:count-boundary-equation} have the same algebraic
multiplicities. 
By \eqref{eq:count-layer-factorization}, the equation
\[
\mathcal A(\omega)
\binom{\phi}{\psi}=0
\]
is equivalent to
\[
\eta=0,\qquad
[\Lambda_i(\tau\omega)-\delta\Lambda_e(\omega)]g=0,
\]
where
\[
\eta=\bm S_D^{\tau\omega}\phi-\bm S_D^\omega\psi,
\qquad
g=\bm S_D^{\tau\omega}\phi.
\]
Both factors multiplying $\mathcal A(\omega)$ in
\eqref{eq:count-layer-factorization} and their
inverses depend holomorphically on $\omega$.
Consequently, this transformation preserves
the orders of vanishing of holomorphic root
functions. 
Since the identity operator $I$ is invertible
for every $\omega$, the characteristic values
of the block operator on the right-hand side of
\eqref{eq:count-layer-factorization}, with their
algebraic multiplicities, coincide with those of
$\Lambda_i(\tau\omega)-\delta\Lambda_e(\omega)$.
As the factors multiplying $\mathcal A(\omega)$
in \eqref{eq:count-layer-factorization} and their
inverses are holomorphic in $\omega$,
\eqref{eq:A_F} and
\eqref{eq:count-boundary-equation}
have the same characteristic values,
with the same algebraic multiplicities. This conclusion also holds with the $L^2(\partial D)^3$
densities used in \eqref{eq:A_F}. Put
$g_m=\partial_\omega^m g(\omega_0)/m!$.
If $g(\omega)$ satisfies the boundary condition in
\eqref{eq:count-root-orders}, then
\begin{equation}\label{eq:count-boundary-coefficients}
\sum_{j=0}^{m}\frac{1}{j!}
 \left.
 \partial_\omega^j
 [\Lambda_i(\tau\omega)-\delta\Lambda_e(\omega)]
 \right|_{\omega=\omega_0}g_{m-j}=0,
 \qquad 0\le m<k.
\end{equation}
For fixed $\epsilon>0$ and $\delta>0$, regularity for
\eqref{eq:elas_system} on the smooth interfaces gives
$g_0\in C^\infty(\partial D)^3$. Applying the same regularity
successively in \eqref{eq:count-boundary-coefficients}
gives $g_m\in C^\infty(\partial D)^3$ for $m<k$.
The inverses in \eqref{eq:count-traction-maps} then give
smooth layer-density coefficients. Hence every finite
order in \eqref{eq:count-root-orders} is also realized
with $L^2(\partial D)^3$ densities.

By \eqref{eq:count-E-bound}, there exists a fixed
$r_0>0$, smaller than the radius of the frequency
disk, such that
\[
\|E(\omega)\|\le\frac12,
\qquad |\omega|\le r_0.
\]
Let $c>0$ be the lower-bound constant in
\eqref{eq:mass-eigenvalue-window}. Choose $M>0$
sufficiently large that $cM^2\ge2$, and set
\[
r=M\sqrt{\sigma\ell_\epsilon}.
\]
Then \eqref{eq:mass-eigenvalue-window} gives
\[
r^2t_j\ge cM^2\ge2,
\qquad 1\le j\le24.
\]
Since $r_0$ and $M$ are fixed, the condition
\[
\sigma\ell_\epsilon<\frac{r_0^2}{M^2}
\]
ensures $r<r_0$. This condition holds for
sufficiently small $\sigma\ell_\epsilon$. For $r\le|\omega|\le r_0$,
\[
|1-\omega^2t_j|
\ge|\omega|^2t_j-1\ge1.
\]
For $\operatorname{Re}\omega=0$,
\[
|1-\omega^2t_j|
=1+|\omega|^2t_j\ge1.
\]
Since $I-\omega^2J=I$ on $\ker J$, the spectral
theorem gives
\begin{equation}\label{eq:count-inverse}
\|(I-\omega^2J)^{-1}\|\le1
\end{equation}
for $r\le|\omega|\le r_0$ and for
$\operatorname{Re}\omega=0$, $|\omega|\le r_0$.
Consequently, for $0\le h\le1$,
\begin{equation}\label{eq:count-homotopy-factorization}
I-\omega^2J+hE(\omega)
=(I-\omega^2J)
\bigl[I+h(I-\omega^2J)^{-1}E(\omega)\bigr]
\end{equation}
is invertible on these sets, since
\[
\|h(I-\omega^2J)^{-1}E(\omega)\|
\le\frac12.
\]

Let $J^{1/2}$ be the nonnegative square root of $J$.
Since $\operatorname{ran}J$ has dimension $24$ and
$I+hE(\omega)$ is invertible for $|\omega|\le r_0$, define
\begin{equation}\label{eq:count-determinant}
d_h(\omega)=\det\nolimits_{\operatorname{ran}J}
\left[
 I_{\operatorname{ran}J}
 -\omega^2\left.
 J^{1/2}(I+hE(\omega))^{-1}J^{1/2}
 \right|_{\operatorname{ran}J}
\right].
\end{equation}
For $u\in\mathcal H$ and $v\in\operatorname{ran}J$, consider
\begin{equation}\label{eq:count-two-variable-system}
\begin{cases}
(I+hE(\omega))u-\omega^2J^{1/2}v=0,\\
v-J^{1/2}u=0.
\end{cases}
\end{equation}
Substituting $v=J^{1/2}u$ in
\eqref{eq:count-two-variable-system} gives
$[I-\omega^2J+hE(\omega)]u=0$.
Substituting
$u=\omega^2(I+hE(\omega))^{-1}J^{1/2}v$ instead gives
\begin{equation}\label{eq:count-finite-equation}
\left[
 I_{\operatorname{ran}J}
 -\omega^2\left.
 J^{1/2}(I+hE(\omega))^{-1}J^{1/2}
 \right|_{\operatorname{ran}J}
\right]v=0.
\end{equation}
Both substitutions have holomorphic inverses on the
solutions of \eqref{eq:count-two-variable-system} and
remain valid to every order in $\omega-\omega_0$.
Thus the zeros in \eqref{eq:count-determinant}, with their
orders, are precisely the characteristic values of
$I-\omega^2J+hE(\omega)$ with their algebraic multiplicities.
In particular,
\begin{equation}\label{eq:count-unperturbed-determinant}
d_0(\omega)=\prod_{j=1}^{24}(1-\omega^2t_j).
\end{equation}
By \eqref{eq:mass-eigenvalue-window}, the positive zeros
$t_j^{-1/2}$ in \eqref{eq:count-unperturbed-determinant}
all lie in $|\omega|<r$.
Equation \eqref{eq:count-homotopy-factorization} excludes
zeros of \eqref{eq:count-determinant} from
$\partial\{\operatorname{Re}\omega>0,\ |\omega|<r\}$
for every $h\in[0,1]$. The argument principle
\cite{SteinShakarchi} therefore gives
\begin{equation}\label{eq:count-contour-integral}
\frac{1}{2\pi\mathrm i}
\int_{\partial\{\operatorname{Re}\omega>0,\ |\omega|<r\}}
 \frac{d_h'(\omega)}{d_h(\omega)}\,d\omega
 =24,\qquad 0\le h\le1.
\end{equation}
The contour is positively oriented. The integral is integer
valued and continuous in $h$, and
\eqref{eq:count-unperturbed-determinant} gives its value at
$h=0$.
At $h=1$, \eqref{eq:count-contour-integral} gives
exactly $24$ characteristic values of
\eqref{eq:count-energy-pencil} in
\[
\{\operatorname{Re}\omega>0,\ |\omega|<r\},
\]
counted with algebraic multiplicity. By
\eqref{eq:count-homotopy-factorization}, there are
no characteristic values in
$r\le|\omega|<r_0$. Since
\eqref{eq:count-energy-pencil} and \eqref{eq:A_F}
have the same characteristic values with the same
algebraic multiplicities, the system \eqref{eq:elas_system}
has exactly $24$ resonances in
\[
\{\operatorname{Re}\omega>0,\ |\omega|<r_0\}.
\]
Moreover, every such resonance satisfies
\[
|\omega|<r=M\sqrt{\sigma\ell_\epsilon},
\]
which gives the upper bound in
\eqref{eq:uniform-frequency-window}.

It remains to establish the lower bound. By
\eqref{eq:mass-eigenvalue-window},
\[
\|J\|\le\frac{C}{\sigma}.
\]
Consequently, \eqref{eq:mass-eigenvalue-window}
and \eqref{eq:count-E-bound} give
\[
\begin{aligned}
\|\omega^2J\|+\|E(\omega)\|
&\le Cc_0^2
+C(c_0\sqrt{\sigma}+c_0^2\sigma)<1,
\\
&\hspace{2cm}|\omega|\le c_0\sqrt{\sigma},
\end{aligned}
\]
after choosing $c_0>0$ sufficiently small and then
$\sigma\ell_\epsilon$ sufficiently small.
It follows from the Neumann series that
$I-\omega^2J+E(\omega)$ is invertible for
$|\omega|\le c_0\sqrt{\sigma}$.
Thus no resonance lies in this disk, and every
resonance satisfies
\[
|\omega|>c_0\sqrt{\sigma}.
\]
Combining this lower bound with the upper bound
established above, we conclude that the system
\eqref{eq:elas_system} has exactly $24$ resonances
in $\{\operatorname{Re}\omega>0,\ |\omega|<r_0\}$,
counted with algebraic multiplicity, and every
such resonance satisfies
\[
c_0\sqrt{\sigma}<|\omega|
<M\sqrt{\sigma\ell_\epsilon}.
\]
It remains to prove that
$\operatorname{Im}\omega<0$.

Let $u\ne0$ satisfy \eqref{eq:elas_system} with $u^i=0$
and $\operatorname{Re}\omega>0$. Choose $L$ large enough
that $\overline D\subset B(0,L)$, and let
$\bm n=x/L$ on $\partial B(0,L)$.
Integration by parts in $D$ and
$B(0,L)\setminus\overline D$, using
$\tau^2/\delta=1/\sigma$ and
$\partial_{\bm\nu}u_-=\delta\partial_{\bm\nu}u_+$, we have
\begin{equation}\label{eq:count-flux}
\begin{aligned}
\operatorname{Im}\int_{\partial B(0,L)}
 (\partial_{\bm n}u)\cdot\overline u\,dS
 =-\rho\operatorname{Im}(\omega^2)
 \left[
 \|u\|_{L^2(B(0,L)\setminus\overline D)^3}^2
 +\sigma^{-1}\|u\|_{L^2(D)^3}^2
 \right].
\end{aligned}
\end{equation}
If $\operatorname{Im}\omega>0$, the outgoing solution
decays exponentially, so letting $L\to\infty$ in
\eqref{eq:count-flux} yields
\[
0=-2\rho\operatorname{Re}\omega\operatorname{Im}\omega
 \left[
 \|u\|_{L^2(\mathbb R^3\setminus\overline D)^3}^2
 +\sigma^{-1}\|u\|_{L^2(D)^3}^2
 \right],
\]
which contradicts $u\ne0$.
If $\omega>0$ is real, put $\bm\theta=x/|x|$.
The outgoing condition gives functions
$u_p^\infty,u_s^\infty$ on $\mathbb S^2$ such that
\begin{equation}\label{eq:count-far-field}
\begin{aligned}
u(x)
 &=\frac{\exp(\mathrm i k_p|x|)}{|x|}
       u_p^\infty(\bm\theta)
   +\frac{\exp(\mathrm i k_s|x|)}{|x|}
       u_s^\infty(\bm\theta)+O(|x|^{-2}),\\
\partial_{\bm n}u(x)
 &=\frac{\mathrm i\rho\omega c_p\exp(\mathrm i k_p|x|)}{|x|}
       u_p^\infty(\bm\theta)
   +\frac{\mathrm i\rho\omega c_s\exp(\mathrm i k_s|x|)}{|x|}
       u_s^\infty(\bm\theta)+O(|x|^{-2}),\\
u_p^\infty(\bm\theta)
 &=(u_p^\infty(\bm\theta)\cdot\bm\theta)\bm\theta,
 \qquad u_s^\infty(\bm\theta)\cdot\bm\theta=0.
\end{aligned}
\end{equation}
Substituting \eqref{eq:count-far-field} into
\eqref{eq:count-flux} and letting $L\to\infty$, we obtain
\[
0=\rho\omega
 \left[
 c_p\|u_p^\infty\|_{L^2(\mathbb S^2)^3}^2
 +c_s\|u_s^\infty\|_{L^2(\mathbb S^2)^3}^2
 \right].
\]
Thus $u_p^\infty=u_s^\infty=0$.
The elastic Rellich theorem \cite{Kupradze} gives
$u=0$ in $\mathbb R^3\setminus\overline D$.
Uniqueness in \eqref{eq:count-interior-dirichlet} with
$g=0$ then gives $u=0$ in $D$, again a contradiction.
Therefore every resonance with
$\operatorname{Re}\omega>0$ satisfies
$\operatorname{Im}\omega<0$.
Together with the resonance count and the two
bounds for $|\omega|$ established above, this
proves \eqref{eq:uniform-frequency-window}.

Now fix $\epsilon>0$.
For this fixed geometry, the calculation giving
\eqref{eq:mass-eigenvalue-window} yields
\[
\frac{c_\epsilon}{\sigma}\le t_j\le
\frac{C_\epsilon}{\sigma},\qquad1\le j\le24.
\]
The argument in \eqref{eq:count-inverse}--
\eqref{eq:count-contour-integral} therefore applies with
$r=M_\epsilon\sqrt\sigma$ and gives $24$ resonances
with positive real part and $|\omega|=O_\epsilon(\sqrt\sigma)$.
Write $\omega=\sqrt\sigma\,z$, so $z$ is bounded.
Holomorphy of \eqref{eq:count-traction-maps} gives
\begin{equation}\label{eq:count-exterior-variation}
\|\Lambda_e(\omega)-\Lambda_e(0)\|
 _{\mathcal L(H^{1/2}(\partial D)^3,H^{-1/2}(\partial D)^3)}
 \le C_\epsilon|\omega|.
\end{equation}
Since $\tau^2\omega^2=\delta z^2$, integration by parts
in \eqref{eq:count-interior-dirichlet}, followed by
\eqref{eq:count-boundary-equation}, gives
\begin{equation}\label{eq:count-interior-weak}
\begin{aligned}
a_D(u_-,\varphi)
 =\delta\bigl[\rho z^2(u_-,\varphi)_{L^2(D)^3}
 +\langle\Lambda_e(\omega)(u_-|_{\partial D}),
                      \varphi|_{\partial D}\rangle\bigr],
 \quad\varphi\in H^1(D)^3.
\end{aligned}
\end{equation}
Decompose $u_-=u_{\bm c}+q$, with $u_{\bm c}$ as in
\eqref{eq:u_c} and
$(q,\bm\alpha^p)_{L^2(D)^3}=0$ for $1\le p\le24$.
For $\varphi\in H^1(D)^3$ satisfying
$(\varphi,\bm\alpha^p)_{L^2(D)^3}=0$ for $1\le p\le24$,
equation \eqref{eq:count-interior-weak} becomes
\begin{equation}\label{eq:count-complement-equation}
\begin{aligned}
a_D(q,\varphi)
 &-\delta\rho z^2(q,\varphi)_{L^2(D)^3}
  -\delta\langle\Lambda_e(\omega)(q|_{\partial D}),
                         \varphi|_{\partial D}\rangle\\
 &=\delta\langle\Lambda_e(\omega)(u_{\bm c}|_{\partial D}),
                         \varphi|_{\partial D}\rangle.
\end{aligned}
\end{equation}
The estimate used in \eqref{eq:count-korn-bound} gives
$\|q\|_{H^1(D)^3}^2\le Ca_D(q,q)$.
For bounded $z$, \eqref{eq:count-exterior-variation} and
the trace theorem give
\[
\begin{aligned}
\bigl|\delta\rho z^2(q,\varphi)_{L^2(D)^3}
 &+\delta\langle\Lambda_e(\omega)(q|_{\partial D}),
                          \varphi|_{\partial D}\rangle\bigr|\\
 &\le C_\epsilon\delta
       \|q\|_{H^1(D)^3}\|\varphi\|_{H^1(D)^3}.
\end{aligned}
\]
Thus, for sufficiently small $\sigma$,
\eqref{eq:count-complement-equation} has a unique
solution for each $\bm c$, given by a convergent Neumann
series. This solution is linear in $\bm c$, holomorphic
in $z$, and satisfies
\begin{equation}\label{eq:count-q-bound}
\|q\|_{H^1(D)^3}\le C_\epsilon\delta\|\bm c\|.
\end{equation}
Using this solution of \eqref{eq:count-complement-equation},
we define $R_{\delta,\sigma}(z)$ by
\begin{equation}\label{eq:count-remainder-definition}
\begin{aligned}
(R_{\delta,\sigma}(z)\bm c)_p
 ={}&-\langle[\Lambda_e(\omega)-\Lambda_e(0)]
            (u_{\bm c}|_{\partial D}),
            \bm\alpha^p|_{\partial D}\rangle\\
 &-\langle\Lambda_e(\omega)(q|_{\partial D}),
            \bm\alpha^p|_{\partial D}\rangle,
 \qquad1\le p\le24.
\end{aligned}
\end{equation}
Equations \eqref{eq:UVp02} and
\eqref{eq:count-traction-maps} give
$\Lambda_e(0)(\bm\alpha^p|_{\partial D})=\bm\zeta^p$.
Setting $\varphi=\bm\alpha^p$ in
\eqref{eq:count-interior-weak}, and using
\eqref{eq:UV}, $e(\bm\alpha^p)=0$, and
$(q,\bm\alpha^p)_{L^2(D)^3}=0$, we have
\begin{equation}\label{eq:count-reduced-matrix}
\bigl[\mathbb V-\rho z^2\mathbb U+R_{\delta,\sigma}(z)\bigr]
 \bm c=0,
\end{equation}
where $\|R_{\delta,\sigma}(z)\| \le C_\epsilon(|\omega|+\delta) \le C_\epsilon\sqrt\sigma$. The matrix in \eqref{eq:count-remainder-definition} is
holomorphic in $z$. Solving
\eqref{eq:count-complement-equation} eliminates an
invertible holomorphic operator, so
\eqref{eq:count-reduced-matrix} preserves algebraic
multiplicities, by the same order-of-vanishing argument
as \eqref{eq:count-root-orders}.

The generalized eigenvalues in the theorem satisfy
\begin{equation}\label{eq:count-static-determinant}
\det(\mathbb V-\rho z^2\mathbb U)
 =\det(\mathbb U)\prod_{j=1}^{24}(g_j-\rho z^2).
\end{equation}
For each distinct $g$ among $g_1,\ldots,g_{24}$, choose
$\eta>0$ so that the closed disk
$|z-\sqrt{g/\rho}|\le\eta$ lies in
$\operatorname{Re}z>0$ and satisfies
\[
|\rho z^2-g|<|\rho z^2-g_j|
\quad\text{whenever }g_j\ne g.
\]
On $|z-\sqrt{g/\rho}|=\eta$, the determinant in
\eqref{eq:count-static-determinant} is nonzero and
\eqref{eq:count-reduced-matrix} gives, for sufficiently
small $\sigma$,
\[
\begin{aligned}
\bigl|\det(\mathbb V-\rho z^2\mathbb U+R_{\delta,\sigma}(z))
 -\det(\mathbb V-\rho z^2\mathbb U)\bigr|
 <|\det(\mathbb V-\rho z^2\mathbb U)|.
\end{aligned}
\]
Rouch\'e's theorem \cite{SteinShakarchi} therefore gives
as many zeros of the determinant in
\eqref{eq:count-reduced-matrix} in
$|z-\sqrt{g/\rho}|<\eta$ as the multiplicity of $g$.
Since $\mathbb U^{-1/2}\mathbb V\mathbb U^{-1/2}$ is
real symmetric with eigenvalues $g_1,\ldots,g_{24}$,
every such zero satisfies
\[
\begin{aligned}
|\rho z^2-g|
 &=\min_{1\le j\le24}|\rho z^2-g_j|\\
 &\le\|\mathbb U^{-1/2}R_{\delta,\sigma}(z)
                         \mathbb U^{-1/2}\|
 \le C_\epsilon\sqrt\sigma.
\end{aligned}
\]
Because $|z+\sqrt{g/\rho}|$ is bounded below on
$|z-\sqrt{g/\rho}|\le\eta$, it follows that
\[
\left|z-\sqrt{\frac g\rho}\right|
 \le C_\epsilon\sqrt\sigma,
\qquad
\left|\omega-\sqrt{\frac{\sigma g}{\rho}}\right|
 \le C_\epsilon\sigma.
\]
The multiplicities of all distinct $g$ sum to $24$.
This proves \eqref{eq:fixed-gap-frequency} with the
stated multiplicities.
\end{proof}

\begin{remark}\label{rem:frequency-limits}
The uniform bounds in \eqref{eq:uniform-frequency-window} hold in the joint asymptotic regime $\epsilon/R\to0$ and $\sigma\ell_\epsilon\to0$, whereas the asymptotic expansion \eqref{eq:fixed-gap-frequency} is established in the limit $\sigma\to0$ with $\epsilon>0$ fixed, and its remainder constant may depend on $\epsilon$. Since $\tau^2/\delta=1/\sigma$ by \eqref{eq:contrast}, the leading-order resonant frequencies in \eqref{eq:fixed-gap-frequency} are precisely the positive roots $\omega$ of the generalized rigid-motion eigenvalue problem
\begin{equation}\label{eq:reso_eq}
 \left(\mathbb V-\frac{\rho\omega^2}{\sigma}\mathbb U\right)\bm c=0.
\end{equation}
\end{remark}

For each fixed $\epsilon>0$, equation \eqref{eq:fixed-gap-frequency} reduces the leading-order resonant frequencies to the generalized eigenvalue problem $\mathbb V\bm c=g\mathbb U\bm c$. We now transform this system to a standard real symmetric eigenvalue problem, exploit the square symmetry of $D$ to block-diagonalize it into matrices of order at most three, and determine the asymptotic behavior of all $24$ eigenvalues as $\epsilon/R\to0$.

For $1\le l\le4$, set $\bm t_l=\bm b_l+C(\bm c^l)\bm r_l$ as in \eqref{eq:UVp06}, and define the block-diagonal matrices
\begin{equation}\label{eq:M}
\begin{gathered}
 P_l=\begin{pmatrix}I_3&C(\bm c^l)\\0&I_3\end{pmatrix},
 \qquad P=\operatorname{diag}_{l=1}^4 P_l,
 \qquad M=\operatorname{diag}_{l=1}^4(mI_3,jI_3),\\
 \bm z=M^{1/2}P\bm c,
 \qquad \mathbb K=M^{-1/2}P^{-\top}\mathbb VP^{-1}M^{-1/2}.
\end{gathered}
\end{equation}
Here $P\bm c=((\bm t_l,\bm r_l)^\top)_{l=1}^4$ gives the centered translation and rotation coordinates on each ball. By \eqref{eq:Ufull} and \eqref{eq:UVp08}, $\mathbb U=P^\top MP$. 
Consequently, the generalized eigenvalue problem $\mathbb V\bm c=g\mathbb U\bm c$ is equivalent to the standard eigenvalue problem
\begin{equation}\label{eq:EVP}
 \mathbb K\bm z=g\bm z.
\end{equation}
By Lemma~\ref{le:UV}, $\mathbb K$ is real, symmetric, and positive definite.

Let $O\in\mathbb R^{3\times3}$ be an orthogonal matrix ($O^\top O=I_3$) leaving $D$ invariant ($OD=D$), and let $\pi_O$ be the induced permutation of $\{1,2,3,4\}$ defined by $O\bm c^l=\bm c^{\pi_O(l)}$. For any vector field $u$, define $(T_O u)(x)=Ou(O^{-1}x)$. On each ball $D_l$, the identity
\[
 O\bigl(\bm t_l+(O^{-1}x-\bm c^l)\times\bm r_l\bigr)
 =O\bm t_l+(x-O\bm c^l)\times\bigl((\det O)O\bm r_l\bigr)
\]
shows that $u_{\bm c}\mapsto T_O u_{\bm c}$ maps the centered translation and rotation coefficients $(\bm t_l,\bm r_l)$ on $D_l$ to $(O\bm t_l,(\det O)O\bm r_l)$ on $D_{\pi_O(l)}$. In the normalized coordinates $\bm z=(\bm z_1,\dots,\bm z_4)^\top$ with $\bm z_l=\operatorname{diag}(m^{1/2}I_3,j^{1/2}I_3)(\bm t_l,\bm r_l)^\top$, this action is represented by the orthogonal matrix $\mathsf T_O\in\mathbb R^{24\times24}$ defined blockwise by
\begin{equation}\label{eq:rigid-orthogonal-action}
 (\mathsf T_O\bm z)_{\pi_O(l)}
 =\begin{pmatrix}O&0\\0&(\det O)O\end{pmatrix}\bm z_l,
 \qquad 1\le l\le4.
\end{equation}
Because $O$ is orthogonal,
\[
 e(T_O u)(x)=O\,e(u)(O^{-1}x)\,O^\top,
 \qquad
 \operatorname{div}(T_O u)(x)=(\operatorname{div}u)(O^{-1}x).
\]
Changing variables in \eqref{eq:UV} and \eqref{eq:Vanother} shows that both the exterior static elastic energy $a_e(\cdot,\cdot)$ and the interior $L^2(D)^3$ inner product are invariant under $T_O$. By uniqueness of the exterior Dirichlet problem \eqref{eq:UVp02} and the definition of $\mathbb K$ in \eqref{eq:M}, it follows that
\begin{equation}\label{eq:K-commutation}
 \mathsf T_O^\top\mathbb K\mathsf T_O=\mathbb K,
 \qquad \mathbb K\mathsf T_O=\mathsf T_O\mathbb K.
\end{equation}

The symmetry group of $D$ is the $16$-element point group $D_{4h}$, generated by the $\pi/2$ rotation about the $x_3$-axis, the reflection across the plane $x_2=0$, and the reflection across the plane $x_3=0$:
\begin{equation}\label{eq:square-actions}
 O_R=\begin{pmatrix}0&-1&0\\1&0&0\\0&0&1\end{pmatrix},
 \qquad O_S=\operatorname{diag}(1,-1,1),
 \qquad O_H=\operatorname{diag}(1,1,-1).
\end{equation}
Note that $O_H$ commutes with both $O_R$ and $O_S$, while $O_R^2=\operatorname{diag}(-1,-1,1)$ commutes with $O_R,O_S,O_H$. For a nonzero vector $v\in\mathbb R^{24}$, we assign symmetry labels according to the action of $\mathsf T_{O_R}$, $\mathsf T_{O_S}$, and $\mathsf T_{O_H}$ as follows. The one-dimensional sectors $A_1^\pm,A_2^\pm,B_1^\pm,B_2^\pm$ consist of simultaneous eigenvectors satisfying
\[
 \mathsf T_{O_R}v=\eta_R v,\qquad
 \mathsf T_{O_S}v=\eta_S v,\qquad
 \mathsf T_{O_H}v=\eta_H v,
\]
where the superscript $+$ or $-$ indicates $\eta_H=+1$ or $\eta_H=-1$, respectively, and $A_1,A_2,B_1,B_2$ correspond respectively to
\[
 (\eta_R,\eta_S)=(1,1),\quad(1,-1),\quad(-1,1),\quad(-1,-1).
\]
The two-dimensional sectors $E^\pm$ are spanned by pairs $(v_x,v_y)$ labeled $E_x^\pm$ and $E_y^\pm$ that satisfy
\begin{equation}\label{eq:E-actions}
\begin{gathered}
 \mathsf T_{O_R}v_x=v_y,
 \qquad \mathsf T_{O_R}v_y=-v_x,\\
 \mathsf T_{O_S}v_x=v_x,
 \qquad \mathsf T_{O_S}v_y=-v_y,\\
 \mathsf T_{O_H}v_x=\pm v_x,
 \qquad \mathsf T_{O_H}v_y=\pm v_y.
\end{gathered}
\end{equation}
In particular, $\mathsf T_{O_R}^2 v_x=-v_x$ and $\mathsf T_{O_R}^2 v_y=-v_y$ on $E^\pm$, whereas $\mathsf T_{O_R}^2 v=v$ on all one-dimensional sectors $A_1^\pm,A_2^\pm,B_1^\pm,B_2^\pm$.

To construct an explicit symmetry-adapted orthonormal basis of $\mathbb R^{24}$, define the four orthonormal site-pattern vectors
\begin{equation}\label{eq:sitepatterns}
\begin{aligned}
 h_0&=\tfrac12(1,1,1,1)^\top,
 &h_x&=\tfrac12(-1,1,1,-1)^\top,\\
 h_y&=\tfrac12(1,1,-1,-1)^\top,
 &h_{xy}&=\tfrac12(-1,1,-1,1)^\top.
\end{aligned}
\end{equation}
For $i\in\{x,y,z\}$ and $h=(h_l)_{l=1}^4\in\mathbb R^4$, let $T_i(h)\in\mathbb R^{24}$ denote the vector whose translation block on ball $l$ is $h_l\bm e_i$ (with $\bm e_x=\bm e_1$, $\bm e_y=\bm e_2$, and $\bm e_z=\bm e_3$) and whose remaining entries vanish. We define $R_i(h)\in\mathbb R^{24}$ analogously, with $h_l\bm e_i$ in the rotation block. Table~\ref{tab:basis} lists the resulting $24$ orthonormal columns, grouped into matrices $Q_s$ for each symmetry label $s$. Direct verification using \eqref{eq:rigid-orthogonal-action} and \eqref{eq:square-actions} confirms that every column satisfies the corresponding transformation law above.

\begin{table}[tbp]
\centering
\caption{Orthonormal symmetry-adapted basis blocks $Q_s$ for \eqref{eq:EVP}, labeled by the $D_{4h}$ transformation rules \eqref{eq:square-actions}--\eqref{eq:E-actions}.}\label{tab:basis}
\begin{tabular}{ll}
\toprule
Sector $s$ & Ordered columns of $Q_s$ \\
\midrule
$A_1^+$ & $(T_x(h_x)+T_y(h_y))/\sqrt2$ \\
$A_2^+$ & $(T_x(h_y)-T_y(h_x))/\sqrt2,\quad R_z(h_0)$ \\
$B_1^+$ & $(T_x(h_x)-T_y(h_y))/\sqrt2,\quad R_z(h_{xy})$ \\
$B_2^+$ & $(T_x(h_y)+T_y(h_x))/\sqrt2$ \\
$E_x^+$ & $T_x(h_0),\quad T_y(h_{xy}),\quad R_z(h_y)$ \\
$E_y^+$ & $T_y(h_0),\quad T_x(h_{xy}),\quad -R_z(h_x)$ \\
\midrule
$A_1^-$ & $T_z(h_0),\quad (R_x(h_y)-R_y(h_x))/\sqrt2$ \\
$A_2^-$ & $(R_x(h_x)+R_y(h_y))/\sqrt2$ \\
$B_1^-$ & $(R_x(h_y)+R_y(h_x))/\sqrt2$ \\
$B_2^-$ & $T_z(h_{xy}),\quad (R_x(h_x)-R_y(h_y))/\sqrt2$ \\
$E_x^-$ & $T_z(h_x),\quad R_y(h_0),\quad R_x(h_{xy})$ \\
$E_y^-$ & $T_z(h_y),\quad -R_x(h_0),\quad -R_y(h_{xy})$ \\
\bottomrule
\end{tabular}
\end{table}

Let $Q\in\mathbb R^{24\times24}$ be the orthogonal matrix whose columns consist of the blocks $Q_s$ arranged in the order of Table~\ref{tab:basis}. We claim that
\begin{equation}\label{eq:QKQ}
\begin{aligned}
 Q^\top\mathbb KQ=\operatorname{diag}\bigl(&K_{A_1^+},K_{A_2^+},
 K_{B_1^+},K_{B_2^+},K_{E^+},K_{E^+},\\
 &K_{A_1^-},K_{A_2^-},K_{B_1^-},K_{B_2^-},K_{E^-},K_{E^-}\bigr),\\
 K_s&=Q_s^\top\mathbb KQ_s,\qquad
 K_{E^\pm}=Q_{E_x^\pm}^\top\mathbb KQ_{E_x^\pm}.
\end{aligned}
\end{equation}
Indeed, each distinct row $s$ of Table~\ref{tab:basis} is uniquely characterized by the triple of eigenvalues $(\eta_{R^2},\eta_S,\eta_H)$ of the commuting symmetric orthogonal operators $(\mathsf T_{O_R}^2,\mathsf T_{O_S},\mathsf T_{O_H})$, except that $A_1^\pm$ and $B_1^\pm$ share $(1,1,\pm1)$ while $A_2^\pm$ and $B_2^\pm$ share $(1,-1,\pm1)$, and these pairs are separated by the eigenvalue $\eta_R=\pm1$ of $\mathsf T_{O_R}$. Since $\mathbb K$ commutes with $\mathsf T_O$ by \eqref{eq:K-commutation}, it preserves every eigenspace of $\mathsf T_{O_H}$, $\mathsf T_{O_S}$, $\mathsf T_{O_R}^2$, and $\mathsf T_{O_R}$. Because eigenvectors of a symmetric or orthogonal matrix with distinct eigenvalues are orthogonal, $Q_s^\top\mathbb KQ_t=0$ whenever $s\ne t$. Moreover, \eqref{eq:E-actions} gives $\mathsf T_{O_R}Q_{E_x^\pm}=Q_{E_y^\pm}$, so \eqref{eq:K-commutation} yields
\[
 Q_{E_y^\pm}^\top\mathbb KQ_{E_y^\pm}
 =Q_{E_x^\pm}^\top\mathsf T_{O_R}^\top\mathbb K\mathsf T_{O_R}Q_{E_x^\pm}
 =Q_{E_x^\pm}^\top\mathbb KQ_{E_x^\pm}=K_{E^\pm}.
\]
This establishes \eqref{eq:QKQ}. The twelve diagonal blocks have orders $1,2,2,1,3,3,2,1,1,2,3,3$, respectively. In particular, every eigenvalue of $K_{E^+}$ and $K_{E^-}$ occurs with multiplicity at least two in the spectrum of $\mathbb K$.

Each block $K_s$ in \eqref{eq:QKQ} is real symmetric and positive definite of order at most three, and hence admits an orthonormal basis of real eigenvectors. For a $2\times2$ block $K_s=\bigl(\begin{smallmatrix}A&B\\B&D\end{smallmatrix}\bigr)$, the eigenvalues are
\begin{equation}\label{eq:quadratic}
 g_{s,\pm}=\frac{A+D\pm\sqrt{(A-D)^2+4B^2}}{2},
\end{equation}
with unit eigenvectors $v_{s,-},v_{s,+}\in\mathbb R^2$. For each $3\times3$ block $K_{E^\pm}$, we order its eigenvalues $g_{E^\pm,1}\le g_{E^\pm,2}\le g_{E^\pm,3}$ with corresponding orthonormal eigenvectors $v_{E^\pm,1},v_{E^\pm,2},v_{E^\pm,3}\in\mathbb R^3$. Lifting each block eigenpair $(g,v)$ to $\mathbb R^{24}$ via \eqref{eq:M}--\eqref{eq:EVP} yields
\begin{equation}\label{eq:omega_qs}
 \bm z_j=Q_s v_{s,j},\qquad
 \bm c_j=P^{-1}M^{-1/2}\bm z_j,\qquad
 \omega_j^{(0)}=\sqrt{\frac{\sigma g_j}{\rho}},
 \qquad 1\le j\le24,
\end{equation}
where $v_{s,j}=1$ for a block of order one, and $\omega_j^{(0)}$ denotes the leading-order resonant frequency in \eqref{eq:fixed-gap-frequency}. Because $\{\bm z_j\}_{j=1}^{24}$ is an orthonormal basis of $\mathbb R^{24}$ and $\mathbb U=P^\top MP$, the rigid-motion eigenvectors satisfy the orthonormality relation
\begin{equation}\label{eq:c-orthonormal}
 \bm c_i^\top\mathbb U\bm c_j=\delta_{ij},
 \qquad \mathbb V\bm c_j=g_j\mathbb U\bm c_j,
 \qquad 1\le i,j\le24.
\end{equation}
Table~\ref{tab:allmodes} enumerates the $24$ eigenpairs in the order of Table~\ref{tab:basis} (which need not be globally nondecreasing in $g_j$, but lists the same eigenvalues with the same multiplicities as in Theorem~\ref{thm:frequency-count}).

\begin{table}[tbp]
\centering
\caption{Enumeration of the $24$ eigenpairs of \eqref{eq:EVP} obtained from \eqref{eq:QKQ} and \eqref{eq:omega_qs}, with $Q_s$ given in Table~\ref{tab:basis}. In the last column, $\ell=\log(R/\epsilon)$, $d_\pm$ are given in \eqref{eq:dpm}, and $\Theta(1)$ denotes a quantity bounded above and below by positive constants independent of $\epsilon$ as $\epsilon/R\to0$.}\label{tab:allmodes}
\begin{tabular}{clll}
\toprule
Index $j$ & Eigenvalue $g_j$ & Eigenvector $\bm z_j$ & Narrow-gap scale ($\epsilon/R\to0$) \\
\midrule
1 & $g_{A_1^+}$ & $Q_{A_1^+}$ & $\frac{\pi R}{m}(2L)\ell+O(1)$ \\
2 & $g_{A_2^+,-}$ & $Q_{A_2^+}v_{A_2^+,-}$ & $\Theta(1)$ \\
3 & $g_{A_2^+,+}$ & $Q_{A_2^+}v_{A_2^+,+}$ & $\frac{\pi R}{m}(12\mu)\ell+O(1)$ \\
4 & $g_{B_1^+,-}$ & $Q_{B_1^+}v_{B_1^+,-}$ & $\Theta(1)$ \\
5 & $g_{B_1^+,+}$ & $Q_{B_1^+}v_{B_1^+,+}$ & $\frac{\pi R}{m}(2L)\ell+O(1)$ \\
6 & $g_{B_2^+}$ & $Q_{B_2^+}$ & $\frac{\pi R}{m}(2\mu)\ell+O(1)$ \\
7, 8 & $g_{E^+,1}$ & $Q_{E_x^+}v_{E^+,1},\; Q_{E_y^+}v_{E^+,1}$ & $\Theta(1)$ \\
9, 10 & $g_{E^+,2}$ & $Q_{E_x^+}v_{E^+,2},\; Q_{E_y^+}v_{E^+,2}$ & $\frac{\pi R}{m}d_-\ell+O(1)$ \\
11, 12 & $g_{E^+,3}$ & $Q_{E_x^+}v_{E^+,3},\; Q_{E_y^+}v_{E^+,3}$ & $\frac{\pi R}{m}d_+\ell+O(1)$ \\
\midrule
13 & $g_{A_1^-,-}$ & $Q_{A_1^-}v_{A_1^-,-}$ & $\Theta(1)$ \\
14 & $g_{A_1^-,+}$ & $Q_{A_1^-}v_{A_1^-,+}$ & $\Theta(1)$ \\
15 & $g_{A_2^-}$ & $Q_{A_2^-}$ & $\frac{\pi R}{m}(5\mu)\ell+O(1)$ \\
16 & $g_{B_1^-}$ & $Q_{B_1^-}$ & $\Theta(1)$ \\
17 & $g_{B_2^-,-}$ & $Q_{B_2^-}v_{B_2^-,-}$ & $\Theta(1)$ \\
18 & $g_{B_2^-,+}$ & $Q_{B_2^-}v_{B_2^-,+}$ & $\frac{\pi R}{m}(9\mu)\ell+O(1)$ \\
19, 20 & $g_{E^-,1}$ & $Q_{E_x^-}v_{E^-,1},\; Q_{E_y^-}v_{E^-,1}$ & $\Theta(1)$ \\
21, 22 & $g_{E^-,2}$ & $Q_{E_x^-}v_{E^-,2},\; Q_{E_y^-}v_{E^-,2}$ & $\Theta(1)$ \\
23, 24 & $g_{E^-,3}$ & $Q_{E_x^-}v_{E^-,3},\; Q_{E_y^-}v_{E^-,3}$ & $\frac{\pi R}{m}(7\mu)\ell+O(1)$ \\
\bottomrule
\end{tabular}
\end{table}

The reduction \eqref{eq:QKQ} and the enumeration in Table~\ref{tab:allmodes} hold for every fixed positive gap $\epsilon$. We now combine this symmetry decomposition with the asymptotic estimate \eqref{eq:aVa} for $\mathbb V$ to determine the behavior of the $24$ eigenvalues $g_j$ as $\epsilon/R\to0$. The next proposition establishes the narrow-gap scales recorded in the last column of Table~\ref{tab:allmodes}.

\begin{proposition}[Narrow-gap asymptotics of the generalized eigenvalues]\label{prop:static-scales}
Fix $R,\lambda,\mu$, recall $L=\lambda+2\mu$, and set $\ell=\log(R/\epsilon)$. Define
\begin{equation}\label{eq:dpm}
 d_{\pm}=L+\frac72\mu\pm
 \sqrt{\left(L-\frac32\mu\right)^2+10\mu^2}.
\end{equation}
As $\epsilon/R\to0$, twelve eigenvalues of \eqref{eq:EVP}, indexed according to Table~\ref{tab:allmodes}, satisfy
\begin{equation}\label{eq:12d}
 g_j=\frac{\pi R}{m}d_j\ell+O(1),
 \qquad
 \begin{array}{c|ccccccccc}
 j&1&3&5&6&9,10&11,12&15&18&23,24\\ \hline
 d_j&2L&12\mu&2L&2\mu&d_-&d_+&5\mu&9\mu&7\mu
 \end{array}.
\end{equation}
The remaining twelve eigenvalues, corresponding to indices $2,4,7,8,13,14,16,17,19,20,21,22$ in Table~\ref{tab:allmodes}, satisfy
\[
 0<c\le g_j\le C,
\]
where $c,C>0$ are independent of sufficiently small $\epsilon$.
\end{proposition}

\begin{proof}
For each edge $e=(l,k)\in\mathcal E$, substituting $\bm b_l=\bm t_l-\bm c^l\times\bm r_l$, $\bm b_k=\bm t_k-\bm c^k\times\bm r_k$, and $\bm p_e-\bm c^l=a\bm n_e$, $\bm p_e-\bm c^k=-a\bm n_e$ into \eqref{eq:d_e} gives
\begin{equation}\label{eq:d_e_neckcenter}
 \bm d_e=\bm t_l-\bm t_k
 +a\bm n_e\times(\bm r_l+\bm r_k).
\end{equation}
Set $b=a\sqrt{m/j}$ and $b_0=\sqrt{5/2}$. Since $a=R+\epsilon/2$ and $j=2mR^2/5$ by \eqref{eq:mjs}, we have
\[
 b=b_0\left(1+\frac{\epsilon}{2R}\right).
\]
Writing $\bm z=M^{1/2}P\bm c$ with blocks $\bm z_l=(\widehat{\bm t}_l,\widehat{\bm r}_l)^\top=(m^{1/2}\bm t_l,j^{1/2}\bm r_l)^\top$, equation \eqref{eq:d_e_neckcenter} becomes
\[
 \sqrt m\,\bm d_e=\widehat{\bm t}_l-\widehat{\bm t}_k
 +b\bm n_e\times(\widehat{\bm r}_l+\widehat{\bm r}_k).
\]
Applying \eqref{eq:aVa} (equivalently \eqref{eq:VGfin}) and \eqref{eq:M}--\eqref{eq:QKQ} to each symmetry block $Q_s$ in Table~\ref{tab:basis}, we have
\begin{equation}\label{eq:Ks2}
\begin{aligned}
 K_s&=\frac{\pi R}{m}\ell\,\mathcal H_s(b)+O(1),\\
 \bm v^\top\mathcal H_s(b)\bm v
 &=m\sum_{e\in\mathcal E}\bm d_e^\top W_e\bm d_e,
 \qquad \bm c=P^{-1}M^{-1/2}Q_s\bm v.
\end{aligned}
\end{equation}
Evaluating the quadratic form on the columns of Table~\ref{tab:basis} yields the explicit block matrices
\begin{align}
 \mathcal H_{A_1^+}&=[2L],
 &\mathcal H_{A_2^+}&=2\mu
 \begin{pmatrix}1&-\sqrt2 b\\-\sqrt2 b&2b^2\end{pmatrix},
 \label{eq:first}\\
 \mathcal H_{B_1^+}&=\begin{pmatrix}2L&0\\0&0\end{pmatrix},
 &\mathcal H_{B_2^+}&=[2\mu],\\
 \mathcal H_{E^+}&=\begin{pmatrix}
 0&0&0\\0&2(L+\mu)&2b\mu\\0&2b\mu&2b^2\mu
 \end{pmatrix},
 &\mathcal H_{A_1^-}&=\begin{pmatrix}0&0\\0&0\end{pmatrix},\\
 \mathcal H_{A_2^-}&=[2b^2\mu],
 &\mathcal H_{B_1^-}&=[0],\\
 \mathcal H_{B_2^-}&=2\mu
 \begin{pmatrix}2&\sqrt2 b\\\sqrt2 b&b^2\end{pmatrix},
 &\mathcal H_{E^-}&=2\mu
 \begin{pmatrix}1&-b&0\\-b&b^2&0\\0&0&0\end{pmatrix}.
 \label{eq:allHblocks}
\end{align}
At $b=b_0=\sqrt{5/2}$, the lower-right $2\times2$ submatrix of $\mathcal H_{E^+}(b_0)$ has characteristic polynomial $d^2-(2L+7\mu)d+10L\mu=0$, whose roots are $d_-$ and $d_+$ in \eqref{eq:dpm}. The eigenvalues of the remaining blocks in \eqref{eq:first}--\eqref{eq:allHblocks} at $b=b_0$ follow immediately from their traces and rank-$1$ structure. Accounting for the two identical copies of $K_{E^+}$ and $K_{E^-}$ in \eqref{eq:QKQ}, there are exactly twelve positive eigenvalues with the coefficients $d_j$ listed in \eqref{eq:12d}, while the other twelve eigenvalues vanish.

Because every entry of $\mathcal H_s(b)$ is a polynomial in $b$ and
\[
 \ell|b-b_0|=O\!\left(\frac{\epsilon}{R}\log\frac{R}{\epsilon}\right)=o(1),
\]
we have $\ell\|\mathcal H_s(b)-\mathcal H_s(b_0)\|=o(1)$ as $\epsilon/R\to0$. Hence
\[
 K_s=\frac{\pi R}{m}\ell\,\mathcal H_s(b_0)+O(1).
\]
By Weyl's inequality for real symmetric matrices, $|\lambda_k(A)-\lambda_k(B)|\le\|A-B\|$, the eigenvalues of $K_s$ differ from those of $\frac{\pi R}{m}\ell\,\mathcal H_s(b_0)$ by $O(1)$. This proves \eqref{eq:12d} and the uniform upper bound $g_j\le C$ for the remaining twelve eigenvalues.

To establish the uniform lower bound $g_j\ge c>0$, fix $\bm c\in\mathbb R^{24}$ and recall the exterior potentials $w_p=\bm S_D[\bm\zeta^p]|_\Omega$ from the proof of Lemma~\ref{le:UV}. Define $W_{\bm c}$ on $\mathbb R^3$ by $W_{\bm c}=u_{\bm c}$ in $D$ and $W_{\bm c}=\sum_{p=1}^{24}c_p w_p$ in $\Omega=\mathbb R^3\setminus\overline D$. By \eqref{eq:UVp02} and \eqref{eq:UVp03}, $W_{\bm c}$ has continuous trace across $\partial D$, satisfies $e(W_{\bm c})=0$ in $D$, and belongs to $\dot H^1(\mathbb R^3)^3$. Using \eqref{eq:Vanother}, \eqref{eq:UVp04}, and the integration-by-parts identity $2\|e(W_{\bm c})\|_{L^2(\mathbb R^3)}^2=\|\nabla W_{\bm c}\|_{L^2(\mathbb R^3)}^2+\|\operatorname{div}W_{\bm c}\|_{L^2(\mathbb R^3)}^2$ together with $\lambda+\mu>0$, we obtain
\begin{equation}\label{eq:v3-uniform-coercivity}
\begin{aligned}
 \bm c^\top\mathbb V\bm c
 &=\mu\|\nabla W_{\bm c}\|_{L^2(\mathbb R^3)}^2
 +(\lambda+\mu)\|\operatorname{div}W_{\bm c}\|_{L^2(\mathbb R^3)}^2
 \ge\mu\|\nabla W_{\bm c}\|_{L^2(\mathbb R^3)}^2,\\
 \bm c^\top\mathbb U\bm c
 &=\|W_{\bm c}\|_{L^2(D)^3}^2
 \le |D|^{2/3}\|W_{\bm c}\|_{L^6(\mathbb R^3)^3}^2
 \le CR^2\|\nabla W_{\bm c}\|_{L^2(\mathbb R^3)}^2,
\end{aligned}
\end{equation}
where the last inequality uses H\"older's inequality, the Sobolev embedding $\dot H^1(\mathbb R^3)\hookrightarrow L^6(\mathbb R^3)$, and $|D|=4m=\frac{16}{3}\pi R^3$. Combining \eqref{eq:EVP} and \eqref{eq:v3-uniform-coercivity} gives $\mathbb K\ge c(\mu/R^2)I_{24}$ with $c>0$ independent of $\epsilon$, completing the proof.
\end{proof}

Since $\pi R/m=3/(4R^2)$ by \eqref{eq:mjs}, substituting Proposition~\ref{prop:static-scales} into \eqref{eq:omega_qs} yields, for the twelve logarithmically stiffened indices in \eqref{eq:12d},
\begin{equation}\label{eq:highfreq}
 \omega_j^{(0)}
 =\frac1R\sqrt{\frac{3\sigma d_j}{4\rho}\log(R/\epsilon)}
 \bigl[1+O(\ell^{-1})\bigr],
\end{equation}
whereas for the remaining twelve indices,
\begin{equation}\label{eq:v3-low-scale}
 \omega_j^{(0)}\asymp
 \frac1R\sqrt{\frac{\sigma\mu}{\rho}}.
\end{equation}
Both \eqref{eq:highfreq} and \eqref{eq:v3-low-scale} describe the leading-order frequencies $\omega_j^{(0)}=\sqrt{\sigma g_j/\rho}$ of \eqref{eq:reso_eq}. By Theorem~\ref{thm:frequency-count}, they approximate the actual outgoing resonances of \eqref{eq:elas_system} up to $O_\epsilon(\sigma)$ for each fixed $\epsilon>0$.

\section{Exterior multipoles and resonant displacement}\label{sec:field}

In this section, we first decompose the spaces of outgoing spherical solutions of $\mathcal L_{\lambda,\mu}u+\rho\omega^2 u=0$ of degree $n\le2$ under the $D_{4h}$ action \eqref{eq:square-actions}, and evaluate the boundary integral $-\int_{\partial D}\bm\zeta^p\,dS$ on the eigenvectors $\bm c_j$ from \eqref{eq:omega_qs}. We then estimate the interior displacement $u|_D$ of \eqref{eq:elas_system} under an incident longitudinal plane wave, first uniformly in $\epsilon$ and then for fixed $\epsilon>0$ by reducing \eqref{eq:elas_system} to a $24\times24$ linear system on $\mathcal U$. This fixed-gap reduction yields quantitative amplification estimates and the leading-order asymptotics of $u|_D$ near each frequency $\sqrt{\sigma g/\rho}$.

Let $r=|x|$ and $\hat x=x/r$ for $x\in\mathbb R^3\setminus\{0\}$, and let $h_n^{(1)}$ denote the spherical Hankel function of the first kind of order $n\ge0$. For each integer $n\ge0$, let $\mathcal Y_n$ be the space of spherical harmonics of degree $n$ on $\mathbb S^2$, and define the spaces of outgoing solutions to $\mathcal L_{\lambda,\mu}u+\rho\omega^2 u=0$ in $\mathbb R^3\setminus\{0\}$ by
\begin{equation}\label{eq:spherical-wave-spaces}
\begin{aligned}
 P_n&=\bigl\{\nabla\bigl(h_n^{(1)}(k_p r)Y(\hat x)\bigr):Y\in\mathcal Y_n\bigr\},\\
 S_n&=\bigl\{\operatorname{curl}\operatorname{curl}\bigl(x\,h_n^{(1)}(k_s r)Y(\hat x)\bigr):Y\in\mathcal Y_n\bigr\},\\
 T_n&=\bigl\{\operatorname{curl}\bigl(x\,h_n^{(1)}(k_s r)Y(\hat x)\bigr):Y\in\mathcal Y_n\bigr\}.
\end{aligned}
\end{equation}
For $n=0$, $\operatorname{curl}(x\,h_0^{(1)}(k_s r))=0$, so $S_0=T_0=\{0\}$ and only $P_0$ is nontrivial. Under the action $(T_O u)(x)=Ou(O^{-1}x)$ for $O\in D_{4h}$, the operators $\nabla$ and $\operatorname{curl}\operatorname{curl}$ commute with $T_O$, whereas $\operatorname{curl}(T_O u)=(\det O)\,T_O(\operatorname{curl}u)$. Consequently, $P_n$ and $S_n$ transform identically to the space of scalar harmonic polynomials of degree $n$, while $T_n$ acquires the additional factor $\det O$. Evaluating the actions of $O_R$, $O_S$, and $O_H$ in \eqref{eq:square-actions} on the harmonic polynomials of degree $0$ ($1$), degree $1$ ($x_1,x_2,x_3$), and degree $2$ ($2x_3^2-x_1^2-x_2^2,x_1^2-x_2^2,x_1x_2,x_1x_3,x_2x_3$), we have the following decompositions
\begin{equation}\label{eq:v3-global-representations}
\begin{aligned}
 P_0&: A_1^+,\\
 P_1,S_1&: E^+\oplus A_1^-,
 &T_1&: E^-\oplus A_2^+,\\
 P_2,S_2&: A_1^+\oplus B_1^+\oplus B_2^+\oplus E^-,
 &T_2&: A_2^-\oplus B_1^-\oplus B_2^-\oplus E^+.
\end{aligned}
\end{equation}
Since $\mathcal L_{\lambda,\mu}+\rho\omega^2$ commutes with $T_O$, uniqueness of the exterior Dirichlet problem implies that an outgoing solution in $\mathbb R^3\setminus\overline D$ inherits the $D_{4h}$ transformation law of its trace on $\partial D$. Therefore, if the boundary data on $\partial D$ belong to a sector of Table~\ref{tab:basis}, then the exterior field can have a nonzero component in a space from \eqref{eq:spherical-wave-spaces} for $n\le2$ only if that sector appears on the corresponding right-hand side of \eqref{eq:v3-global-representations}. In particular, $P_0$ occurs only in $A_1^+$, $P_1$ and $S_1$ occur only in $E^+$ and $A_1^-$, and no component from $P_0,P_1,S_1,T_1$ occurs in $B_1^+$, $B_2^+$, $A_2^-$, $B_1^-$, or $B_2^-$.

Define the matrix $\mathsf F\in\mathbb R^{3\times24}$ and the constant $\kappa>0$ by
\begin{equation}\label{eq:force-matrix-def}
 \mathsf F\bm e_p=-\int_{\partial D}\bm\zeta^p(y)\,dS_y
 \quad(1\le p\le24),
 \qquad
 \kappa=\frac{2c_s^{-3}+c_p^{-3}}{12\pi\rho},
\end{equation}
where $\bm e_p$ is the $p$-th standard basis vector of $\mathbb R^{24}$ and $\bm\zeta^p$ is defined in Lemma~\ref{le:kernel}. For any eigenvector $\bm c_j$ in \eqref{eq:omega_qs} with centered coordinates $P\bm c_j=((\bm t_l^{(j)},\bm r_l^{(j)})^\top)_{l=1}^4$ as in \eqref{eq:M}, pairing $\mathbb V\bm c_j=g_j\mathbb U\bm c_j$ in \eqref{eq:c-orthonormal} with $\sum_{l=1}^4\bm\alpha^{l,i}=\bm e_i\bm 1_D$ ($i=1,2,3$) and using \eqref{eq:UV} and \eqref{eq:UVp08}, we obtain
\begin{equation}\label{eq:v3-force-identities}
 \mathsf F\bm c_j=g_j m\sum_{l=1}^4\bm t_l^{(j)},
 \qquad 1\le j\le24.
\end{equation}
By Table~\ref{tab:basis}, $\sum_{l=1}^4\bm t_l^{(j)}=0$ for every sector except $E_x^+$, $E_y^+$, and $A_1^-$. Specifically, for $\bm z_j=Q_{E_x^+}v$ and $\bm z_j=Q_{E_y^+}v$ with $v=(v_1,v_2,v_3)^\top$, equation \eqref{eq:v3-force-identities} gives $\mathsf F\bm c_j=2g_j\sqrt m\,v_1\bm e_1$ and $\mathsf F\bm c_j=2g_j\sqrt m\,v_1\bm e_2$, respectively. While for $\bm z_j=Q_{A_1^-}v$ with $v=(v_1,v_2)^\top$, it gives $\mathsf F\bm c_j=2g_j\sqrt m\,v_1\bm e_3$.

We next estimate the interior displacement $\|u\|_{L^2(D)^3}$ for \eqref{eq:elas_system} under an incident longitudinal plane wave, first uniformly in $\epsilon$ and then for fixed $\epsilon>0$.

\begin{proposition}\label{prop:uniform-amplification}
Under the hypotheses of Theorem~\ref{thm:frequency-count}, let
$u^i(x)=\bm p\exp(\ii(\omega/c_p)\bm p\cdot x)$ with $\bm p\in\mathbb R^3$ and $|\bm p|=1$.
There exist positive constants $c,C$, independent of $\epsilon$, $\delta$, $\sigma$, and $\bm p$, and a real frequency $\omega_*$ such that the solution $u$ of \eqref{eq:elas_system} at $\omega=\omega_*$ satisfies
\[
 c\sqrt\sigma\le\omega_*\le C\sqrt\sigma,
 \qquad
 \|u\|_{L^2(D)^3}\ge c\sigma^{-1/2}.
\]
\end{proposition}

\begin{proof}
Retain the ball $B$, the space $\mathcal H=H^1(B;\mathbb C^3)$, the exterior Dirichlet-to-Neumann operator $T(\omega)$, the inner product $a_\delta$ in \eqref{eq:count-static-form}, and the operators $J$ and $E(\omega)$ in \eqref{eq:count-J} and \eqref{eq:count-E} from the proof of Theorem~\ref{thm:frequency-count}. Since $u-u^i$ is outgoing outside $B$, the traction on $\partial B$ satisfies $\partial_{\bm n}u=T(\omega)(u|_{\partial B})+\partial_{\bm n}u^i-T(\omega)(u^i|_{\partial B})$. Integrating by parts in $D$ and $B\setminus\overline D$ as in the derivation of \eqref{eq:count-energy-pencil} shows that $u\in\mathcal H$ satisfies
\begin{equation}\label{eq:forced-enclosing-equation}
 [I-\omega^2J+E(\omega)]u=f_\omega,
\end{equation}
where $f_\omega\in\mathcal H$ is defined by
\[
 a_\delta(f_\omega,v)
 =\langle\partial_{\bm n}u^i-T(\omega)(u^i|_{\partial B}),
 v|_{\partial B}\rangle,
 \qquad v\in\mathcal H.
\]
Since $e(\bm p)=0$ in $B$, equation \eqref{eq:count-static-form} gives $a_\delta(\bm p,v)=-\langle T(0)(\bm p|_{\partial B}),v|_{\partial B}\rangle$. Moreover, $\|u^i-\bm p\|_{H^2(B)^3}\le C|\omega|$ uniformly for $|\bm p|=1$ because $B$ is fixed. The trace theorem, \eqref{eq:count-outer-estimate}, and \eqref{eq:count-energy-bound} therefore imply
\begin{equation}\label{eq:f-omega-approx}
 \|f_\omega-\bm p\|_\delta\le C|\omega|,
 \qquad \|\bm p\|_\delta\le C.
\end{equation}

Let $\{w_j\}_{j=1}^{24}$ be $a_\delta$-orthonormal eigenvectors of $J$ corresponding to its positive eigenvalues $t_1\ge\cdots\ge t_{24}>0$, and set $b_j=a_\delta(\bm p,w_j)$. Since $\bm p\in\mathcal U$, we have $\Pi\bm p=\bm p$, and \eqref{eq:count-J} yields
\begin{equation}\label{eq:forced-projection-identity}
 \sum_{j=1}^{24}\sigma t_j|b_j|^2
 =\sigma a_\delta(J\bm p,\bm p)
 =\rho\|\Pi\bm p\|_{L^2(D)^3}^2
 =\rho|D|.
\end{equation}
Hence there exists $j\in\{1,\dots,24\}$ such that $\sigma t_j|b_j|^2\ge\rho|D|/24$. By Bessel's inequality and \eqref{eq:f-omega-approx}, $|b_j|^2\le\|\bm p\|_\delta^2\le C$, so $\sigma t_j\ge c_1>0$. Conversely, $\sigma t_j\le C$ from \eqref{eq:mass-eigenvalue-window} implies $|b_j|\ge c_2>0$.

Set $\omega_*=t_j^{-1/2}>0$, so that $c\sqrt\sigma\le\omega_*\le C\sqrt\sigma$. For sufficiently small $\sigma$, \eqref{eq:count-E-bound} gives $\|E(\omega_*)\|\le1/2$, so $I+E(\omega_*)$ is invertible. Since $\operatorname{rank}J=24$, it follows that $I-\omega_*^2J+E(\omega_*)$ is Fredholm of index zero. By Theorem~\ref{thm:frequency-count}, \eqref{eq:elas_system} has no real resonance in $(0,r_0)$, so \eqref{eq:forced-enclosing-equation} has a unique solution $u\in\mathcal H$ at $\omega=\omega_*$. Taking the $a_\delta$ inner product of \eqref{eq:forced-enclosing-equation} with $w_j$ and using $a_\delta(Ju,w_j)=t_j a_\delta(u,w_j)$ and $\omega_*^2 t_j=1$ gives
\[
 a_\delta(E(\omega_*)u,w_j)=a_\delta(f_{\omega_*},w_j).
\]
By \eqref{eq:count-E-bound} and \eqref{eq:f-omega-approx}, for sufficiently small $\sigma$, there is
\[
 C\omega_*\|u\|_\delta\ge|a_\delta(E(\omega_*)u,w_j)|
 \ge|b_j|-C\omega_*\ge\frac{c_2}{2},
\]
and therefore $\|u\|_\delta\ge c\omega_*^{-1}\ge c\sigma^{-1/2}$.

Taking the real part of the $a_\delta$ inner product of \eqref{eq:forced-enclosing-equation} with $u$ and applying \eqref{eq:count-J}, we have
\[
 (1-\|E(\omega_*)\|)\|u\|_\delta^2
 \le\frac{\rho\omega_*^2}{\sigma}\|\Pi u\|_{L^2(D)^3}^2
 +\|f_{\omega_*}\|_\delta\|u\|_\delta.
\]
For sufficiently small $\sigma$, we have $\|E(\omega_*)\|\le1/4$, $\|f_{\omega_*}\|_\delta\le C$, and $\|f_{\omega_*}\|_\delta\|u\|_\delta\le\frac14\|u\|_\delta^2$. Since $\omega_*^2/\sigma\le C$, it follows that $\|\Pi u\|_{L^2(D)^3}\ge c\|u\|_\delta$, and the $L^2(D)^3$-orthogonality of $\Pi$ yields $\|u\|_{L^2(D)^3}\ge\|\Pi u\|_{L^2(D)^3}\ge c\sigma^{-1/2}$.
\end{proof}

For the remainder of this section, fix $\epsilon>0$ and let $\sigma\to0$ with $0<\delta/\sigma\le\tau_*^2$. Recall $\Lambda_e(\omega):H^{1/2}(\partial D)^3\to H^{-1/2}(\partial D)^3$ from \eqref{eq:count-traction-maps}. For $u^i$ in \eqref{eq:elas_system}, the exterior traction on $\partial D$ equals $\partial_{\bm\nu}u^i+\Lambda_e(\omega)\tr(u-u^i)=\Lambda_e(\omega)\tr u+h_\omega$, where
\begin{equation}\label{eq:field-load}
 h_\omega=\partial_{\bm\nu}u^i-\Lambda_e(\omega)\tr u^i.
\end{equation}

The following lemma reduces \eqref{eq:elas_system} at fixed $\epsilon>0$ to an equivalent $24\times24$ linear system for the rigid-motion coefficients $\bm c$ in \eqref{eq:u_c}, expresses the orthogonal complement of $u_{\bm c}$ in $u|_D$ as a small perturbation, and determines the leading $O(\omega)$ term of the reduced matrix in terms of $\mathsf F$ and $\kappa$ in \eqref{eq:force-matrix-def}.

\begin{lemma}\label{lem:field-schur}
Fix $\epsilon>0$ and $\tau_*>0$, and set
\[
 W=\bigl\{w\in H^1(D)^3:(w,\bm\alpha^p)_{L^2(D)^3}=0,\ 1\le p\le24\bigr\},
 \qquad \gamma=\frac{\rho\omega^2}{\sigma}.
\]
For $|\omega|+\delta$ sufficiently small, there exist a linear map $H(\omega,\delta):\mathbb C^{24}\to W$, a function $d(\omega,\delta;u^i)\in W$, a $24\times24$ matrix $\mathcal R(\omega,\delta)$, and a vector $\bm b(\omega,\delta)\in\mathbb C^{24}$ such that \eqref{eq:elas_system} is equivalent to
\begin{equation}\label{eq:field-schur}
 \bigl[\mathbb V-\gamma\mathbb U+\mathcal R(\omega,\delta)\bigr]\bm c
 =\bm b(\omega,\delta),
 \qquad
 u|_D=u_{\bm c}+H(\omega,\delta)\bm c+\delta d(\omega,\delta;u^i).
\end{equation}
These quantities satisfy
\[
 \|H(\omega,\delta)\|_{\mathcal L(\mathbb C^{24},H^1(D)^3)}\le C_\epsilon\delta,
 \qquad
 \|d(\omega,\delta;u^i)\|_{H^1(D)^3}\le C_\epsilon\|h_\omega\|_{H^{-1/2}(\partial D)^3},
\]
depend holomorphically on $\omega$ whenever $u^i$ is holomorphic in $\omega$, and satisfy
\begin{align}
 \mathcal R(\omega,\delta)&=-\ii\omega\kappa\mathsf F^\top\mathsf F
 +O_\epsilon(|\omega|^2+\delta),\label{eq:field-radiation}\\
 b_p(\omega,\delta)&=
 \langle h_\omega,\tr\bm\alpha^p\rangle
 +O_\epsilon\bigl(\delta\|h_\omega\|_{H^{-1/2}(\partial D)^3}\bigr),
 \qquad 1\le p\le24,\label{eq:field-b}
\end{align}
where $\mathsf F$ and $\kappa$ are defined in \eqref{eq:force-matrix-def} and $h_\omega$ is defined in \eqref{eq:field-load}.
\end{lemma}

\begin{proof}
For sufficiently small $|\omega|$, $\Lambda_e(\omega)=(\tfrac12 I+\bm K_D^{\omega,*})(\bm S_D^\omega)^{-1}$ in \eqref{eq:count-traction-maps} is holomorphic in $\omega$. Differentiating \eqref{eq:funda_sol} at $\omega=0$ gives
\begin{equation}\label{eq:field-layer-derivative}
 \left.\partial_\omega\bm S_D^\omega[f]\right|_{\omega=0}
 =-\ii\kappa\int_{\partial D}f(y)\,dS_y,
 \qquad
 \left.\partial_\omega\bm K_D^{\omega,*}\right|_{\omega=0}=0,
\end{equation}
where the second equality holds because the first expression is constant in the evaluation variable and therefore has zero traction. Differentiating \eqref{eq:count-traction-maps} at $\omega=0$ yields $\Lambda_e'(0)=-\Lambda_e(0)(\left.\partial_\omega\bm S_D^\omega\right|_{\omega=0})(\bm S_D^0)^{-1}$. By Lemma~\ref{le:kernel}, \eqref{eq:jump}, and \eqref{eq:UVp02}, $(\bm S_D^0)^{-1}\tr\bm\alpha^q=\bm\zeta^q$ and $\Lambda_e(0)\tr\bm\alpha^q=\bm\zeta^q$. Using \eqref{eq:force-matrix-def} and \eqref{eq:field-layer-derivative}, we obtain
\[
 (\left.\partial_\omega\bm S_D^\omega\right|_{\omega=0})\bm\zeta^q
 =-\ii\kappa\int_{\partial D}\bm\zeta^q\,dS
 =\ii\kappa\mathsf F\bm e_q
 =\ii\kappa\sum_{i=1}^3(\mathsf F\bm e_q)_i\sum_{l=1}^4\tr\bm\alpha^{l,i}.
\]
Applying $-\Lambda_e(0)$, pairing with $\tr\bm\alpha^p$, and using the symmetry of $\mathbb V$ from Lemma~\ref{le:UV}, we have
\begin{equation}\label{eq:field-traction-coefficients}
\begin{aligned}
 -\langle\Lambda_e(0)\tr\bm\alpha^q,\tr\bm\alpha^p\rangle&=\mathbb V_{pq},\\
 \langle\Lambda_e'(0)\tr\bm\alpha^q,\tr\bm\alpha^p\rangle
 &=-\ii\kappa\sum_{i=1}^3(\mathsf F\bm e_q)_i
 \int_{\partial D}\bm\zeta^p\cdot\bm e_i\,dS
 =\ii\kappa(\mathsf F\bm e_p)\cdot(\mathsf F\bm e_q).
\end{aligned}
\end{equation}

Define the sesquilinear form on $H^1(D)^3$ by
\[
 \mathcal B_{\omega,\delta}(u,v)
 =a_D(u,v)-\rho\tau^2\omega^2(u,v)_{L^2(D)^3}
 -\delta\langle\Lambda_e(\omega)\tr u,\tr v\rangle.
\]
Integrating by parts in $D$ and using $\partial_{\bm\nu}u_-=\delta(\Lambda_e(\omega)\tr u+h_\omega)$ on $\partial D$ shows that \eqref{eq:elas_system} is equivalent on $D$ to
\begin{equation}\label{eq:field-weak-equation}
 \mathcal B_{\omega,\delta}(u|_D,v)
 =\delta\langle h_\omega,\tr v\rangle,
 \qquad v\in H^1(D)^3.
\end{equation}
Decompose $u|_D=u_{\bm c}+w$ with $u_{\bm c}\in\mathcal U$ and $w\in W$. By Korn's inequality \cite[Chapter~3]{AcostaDuran}, $a_D(w,w)\ge c\|w\|_{H^1(D)^3}^2$ for all $w\in W$. Since $|\mathcal B_{\omega,\delta}(w,v)-a_D(w,v)|\le C_\epsilon(|\omega|^2+\delta)\|w\|_{H^1(D)^3}\|v\|_{H^1(D)^3}$ on $W\times W$, a Neumann series gives invertibility of the operator associated with $\mathcal B_{\omega,\delta}$ on $W$ for $|\omega|+\delta$ sufficiently small. Define $H(\omega,\delta)\bm c,d(\omega,\delta;u^i)\in W$ as the unique solutions in $W$ of
\begin{equation}\label{eq:field-complement-solutions}
\begin{aligned}
 \mathcal B_{\omega,\delta}(H\bm c,v)
 &=\delta\langle\Lambda_e(\omega)\tr u_{\bm c},\tr v\rangle,\\
 \mathcal B_{\omega,\delta}(d,v)
 &=\langle h_\omega,\tr v\rangle,
 \qquad v\in W.
\end{aligned}
\end{equation}
Since $e(u_{\bm c})=0$ and $(u_{\bm c},v)_{L^2(D)^3}=0$ for $v\in W$, testing \eqref{eq:field-weak-equation} against $v\in W$ yields $w=H\bm c+\delta d$, with the stated norm bounds and holomorphy in $\omega$.

Testing \eqref{eq:field-weak-equation} against $v=\bm\alpha^p$ ($1\le p\le24$), dividing by $\delta$, and using $e(\bm\alpha^p)=0$, $(w,\bm\alpha^p)_{L^2(D)^3}=0$, and $\tau^2/\delta=1/\sigma$, we get 
\[
 -\gamma(u_{\bm c},\bm\alpha^p)_{L^2(D)^3}
 -\langle\Lambda_e(\omega)\tr u_{\bm c},\tr\bm\alpha^p\rangle
 -\langle\Lambda_e(\omega)\tr(H\bm c),\tr\bm\alpha^p\rangle
 =\langle h_\omega+\delta\Lambda_e(\omega)\tr d,\tr\bm\alpha^p\rangle.
\]
Using \eqref{eq:UV} and \eqref{eq:field-traction-coefficients}, we obtain \eqref{eq:field-schur} with
\[
\begin{aligned}
 \mathcal R_{pq}(\omega,\delta)
 &=-\langle[\Lambda_e(\omega)-\Lambda_e(0)]\tr\bm\alpha^q,\tr\bm\alpha^p\rangle
 -\langle\Lambda_e(\omega)\tr(H\bm e_q),\tr\bm\alpha^p\rangle,\\
 b_p(\omega,\delta)
 &=\langle h_\omega+\delta\Lambda_e(\omega)\tr d,\tr\bm\alpha^p\rangle.
\end{aligned}
\]
Expanding $\Lambda_e(\omega)=\Lambda_e(0)+\omega\Lambda_e'(0)+O_\epsilon(|\omega|^2)$ and applying \eqref{eq:field-traction-coefficients} together with the bounds on $H$ and $d$ yields \eqref{eq:field-radiation} and \eqref{eq:field-b}. Conversely, if $\bm c$ solves \eqref{eq:field-schur}, then $u|_D=u_{\bm c}+H\bm c+\delta d$ satisfies \eqref{eq:field-weak-equation} for all $v\in H^1(D)^3$, and extending $u$ to $\mathbb R^3\setminus\overline D$ by the unique outgoing Dirichlet solution with trace $\tr(u-u^i)$ yields the solution of \eqref{eq:elas_system}.
\end{proof}

For each fixed $\epsilon>0$, set $\bm\varphi_j=u_{\bm c_j}\in\mathcal U$ ($1\le j\le24$) using $\bm c_j$ from \eqref{eq:omega_qs}--\eqref{eq:c-orthonormal}. Then $\{\bm\varphi_j\}_{j=1}^{24}$ is an $L^2(D)^3$-orthonormal basis of $\mathcal U$. For each distinct eigenvalue $g$ of \eqref{eq:EVP}, define
\begin{equation}\label{eq:field-eigenspace-definitions}
\begin{gathered}
 J_g=\{j\in\{1,\ldots,24\}:g_j=g\},
 \qquad
 \Pi_g:L^2(D)^3\to\operatorname{span}\{\bm\varphi_j:j\in J_g\},\\
 F_g=[\mathsf F\bm c_j]_{j\in J_g}\in\mathbb R^{3\times|J_g|},
\end{gathered}
\end{equation}
where $\Pi_g$ is the $L^2(D)^3$-orthogonal projection and $\mathsf F$ is defined in \eqref{eq:force-matrix-def}.

We now apply Lemma~\ref{lem:field-schur} and \eqref{eq:field-eigenspace-definitions} to establish the amplification and leading displacement asymptotics of \eqref{eq:elas_system} at fixed gap $\epsilon>0$ near each frequency $\omega_g=\sqrt{\sigma g/\rho}$.

\begin{theorem}\label{thm:displacement}
Fix $\epsilon>0$ and $\bm p\in\mathbb R^3$ with $|\bm p|=1$, we let
\[
 u^i(x)=\bm p\exp\!\left(\ii\frac{\omega}{c_p}\bm p\cdot x\right),
 \qquad 0<\frac{\delta}{\sigma}\le\tau_*^2.
\]
For each distinct eigenvalue $g$ of \eqref{eq:EVP}, let $J_g$, $\Pi_g$, and $F_g$ be defined in \eqref{eq:field-eigenspace-definitions}, and set $\omega_g=\sqrt{\sigma g/\rho}$. If $F_g^\top\bm p\ne0$, then as $\sigma\to0$ the solution $u$ of \eqref{eq:elas_system} at $\omega=\omega_g$ satisfies
\begin{equation}\label{eq:field-peak}
 \|u\|_{L^2(D)^3}\ge c_{\epsilon,g,\bm p}\sigma^{-1/2},
 \qquad
 \frac{\|(I-\Pi_g)(u|_D)\|_{H^1(D)^3}}
 {\|u\|_{L^2(D)^3}}
 \le C_{\epsilon,g,\bm p}\sqrt\sigma.
\end{equation}
Moreover, for every $\bm p\in\mathbb R^3$ with $|\bm p|=1$, there exists at least one eigenvalue $g$ of \eqref{eq:EVP} such that $F_g^\top\bm p\ne0$.

If, in addition, $F_g$ has full column rank, then for any fixed $C>0$ and any $\omega>0$ satisfying $|\gamma-g|\le C\omega$ with $\gamma=\rho\omega^2/\sigma$, the vector $(A_j)_{j\in J_g}\in\mathbb C^{|J_g|}$ defined by
\[
 (A_j)_{j\in J_g}
 =\bigl[(g-\gamma)I-\ii\kappa\omega F_g^\top F_g\bigr]^{-1}
 F_g^\top\bm p
\]
satisfies
\begin{equation}\label{eq:field-lineshape}
 u|_D=\sum_{j\in J_g}A_j\bm\varphi_j
 +O_{\epsilon,g,C}(1)
 \quad\text{in }H^1(D)^3
\end{equation}
as $\sigma\to0$. In particular, if $F_g^\top\bm p\ne0$, then at $\omega=\omega_g$ ($\gamma=g$),
\[
 \left\|\sum_{j\in J_g}A_j\bm\varphi_j\right\|_{L^2(D)^3}
 =\sqrt{\frac{\rho}{g}}\,\frac{\bigl|(F_g^\top F_g)^{-1}F_g^\top\bm p\bigr|}{\kappa}\,\sigma^{-1/2}.
\]
\end{theorem}

\begin{proof}
By Theorem~\ref{thm:frequency-count} and Lemma~\ref{lem:field-schur}, systems \eqref{eq:elas_system} and \eqref{eq:field-schur} admit a unique solution for sufficiently small real $\omega>0$. Expand $\bm c=\sum_{j=1}^{24}a_j\bm c_j$ and set $\bm a=(a_1,\dots,a_{24})^\top$. By \eqref{eq:c-orthonormal} and the definition of $W$ in Lemma~\ref{lem:field-schur}, we have $a_j=(u|_D,\bm\varphi_j)_{L^2(D)^3}$ for $1\le j\le24$.

For $u^i(x)=\bm p\exp(\ii(\omega/c_p)\bm p\cdot x)$, direct differentiation gives
\[
 \|\tr u^i-\tr\bm p\|_{H^{1/2}(\partial D)^3}
 +\|\partial_{\bm\nu}u^i\|_{H^{-1/2}(\partial D)^3}
 \le C_\epsilon\omega.
\]
Using \eqref{eq:count-exterior-variation} and \eqref{eq:field-load}, we obtain
\[
 \|h_\omega+\Lambda_e(0)\tr\bm p\|_{H^{-1/2}(\partial D)^3}
 \le C_\epsilon\omega.
\]
Since the constant field $\bm p$ belongs to $\mathcal U$, applying \eqref{eq:UV}, \eqref{eq:c-orthonormal}, \eqref{eq:force-matrix-def}, and \eqref{eq:field-traction-coefficients}, we have
\begin{equation}\label{eq:field-load-eigenvalue}
 -\langle\Lambda_e(0)\tr\bm p,\tr\bm\varphi_j\rangle
 =-\langle\Lambda_e(0)\tr\bm\varphi_j,\tr\bm p\rangle
 =\bm p\cdot(\mathsf F\bm c_j)
 =g_j(\bm p,\bm\varphi_j)_{L^2(D)^3}.
\end{equation}
Substituting $\bm c=\sum_{j=1}^{24}a_j\bm c_j$ into \eqref{eq:field-schur}, multiplying on the left by $[\bm c_1,\dots,\bm c_{24}]^\top$, and applying \eqref{eq:c-orthonormal}, \eqref{eq:field-radiation}, \eqref{eq:field-b}, and \eqref{eq:field-load-eigenvalue}, we deduce that
\begin{equation}\label{eq:field-modal}
\begin{gathered}
 \left[\operatorname{diag}_{1\le i\le24}(g_i-\gamma)
 -\ii\kappa\omega\bigl((\mathsf F\bm c_i)\cdot(\mathsf F\bm c_j)\bigr)_{i,j=1}^{24}
 +O_\epsilon(\omega^2+\delta)\right]\bm a
 =\bigl(\bm p\cdot\mathsf F\bm c_i\bigr)_{i=1}^{24}+O_\epsilon(\omega+\delta),\\
 \left\|u|_D-\sum_{j=1}^{24}a_j\bm\varphi_j\right\|_{H^1(D)^3}
 \le C_\epsilon\delta(1+|\bm a|).
\end{gathered}
\end{equation}

Fix a distinct eigenvalue $g$ of \eqref{eq:EVP} with $F_g^\top\bm p\ne0$, and set $\omega=\omega_g=\sqrt{\sigma g/\rho}$. Then $\gamma=g$ and $\delta\le\tau_*^2\sigma=O_{\epsilon,g}(\omega_g^2)$. Taking the rows of \eqref{eq:field-modal} indexed by $j\in J_g$ gives
\[
 |F_g^\top\bm p|\le C_{\epsilon,g}\omega_g|\bm a|+C_{\epsilon,g}(\omega_g+\delta).
\]
Since $F_g^\top\bm p\ne0$ and $\omega_g=\sqrt{\sigma g/\rho}$, it follows that $|\bm a|\ge c_{\epsilon,g,\bm p}\sigma^{-1/2}$ for sufficiently small $\sigma$. By the $L^2(D)^3$-orthonormality of $\{\bm\varphi_j\}_{j=1}^{24}$ and the orthogonality $W\perp\mathcal U$, we have
\[
 \|u\|_{L^2(D)^3}\ge\|\Pi u\|_{L^2(D)^3}=|\bm a|\ge c_{\epsilon,g,\bm p}\sigma^{-1/2},
\]
which proves the first inequality in \eqref{eq:field-peak}. For $i\notin J_g$, we have $g_i-g\ne0$, so the corresponding rows of \eqref{eq:field-modal} yield
\[
 \left(\sum_{i\notin J_g}|a_i|^2\right)^{1/2}
 \le C_{\epsilon,g}(1+\omega_g|\bm a|).
\]
Combining this estimate with the second inequality in \eqref{eq:field-modal} and the definition of $\Pi_g$ in \eqref{eq:field-eigenspace-definitions} gives
\[
 \|(I-\Pi_g)(u|_D)\|_{H^1(D)^3}
 \le C_{\epsilon,g}\bigl(1+\omega_g|\bm a|+\delta(1+|\bm a|)\bigr).
\]
Dividing by $\|u\|_{L^2(D)^3}\ge|\bm a|\ge c_{\epsilon,g,\bm p}\sigma^{-1/2}$ and using $\delta=O_{\epsilon,g}(\omega_g^2)$ establishes the second inequality in \eqref{eq:field-peak}. Moreover, for every unit vector $\bm p\in\mathbb R^3$, we have $\bm p\in\mathcal U$ and $\|\bm p\|_{L^2(D)^3}^2=|D|>0$, so $(\bm p,\bm\varphi_j)_{L^2(D)^3}\ne0$ for at least one index $j$. Since $g_j>0$, equation \eqref{eq:field-load-eigenvalue} implies $\bm p\cdot(\mathsf F\bm c_j)\ne0$, and hence $F_{g_j}^\top\bm p\ne0$.

Now assume that $F_g$ has full column rank and that $\omega>0$ satisfies $|\gamma-g|\le C\omega$. For sufficiently small $\sigma$, we have $\gamma\ge g/2>0$, so $\sigma=\rho\omega^2/\gamma\le 2\rho\omega^2/g$ and $\delta\le\tau_*^2\sigma=O_{\epsilon,g,C}(\omega^2)$. If $J_g\ne\{1,\dots,24\}$, the submatrix of \eqref{eq:field-modal} with both indices outside $J_g$ equals $\operatorname{diag}_{i\notin J_g}(g_i-g)+O_{\epsilon,g,C}(\omega)$, whose inverse is uniformly bounded, while the off-diagonal blocks coupling $J_g$ and $\{1,\dots,24\}\setminus J_g$ have norm $O_{\epsilon,g,C}(\omega)$. Solving the rows indexed by $i\notin J_g$, we get
\[
 \left(\sum_{i\notin J_g}|a_i|^2\right)^{1/2}
 \le C_{\epsilon,g,C}\left(1+\omega\left(\sum_{j\in J_g}|a_j|^2\right)^{1/2}\right),
\]
and substituting into the rows indexed by $J_g$ gives
\begin{equation}\label{eq:field-resonant-equation}
 \bigl[(g-\gamma)I-\ii\kappa\omega F_g^\top F_g
 +O_{\epsilon,g,C}(\omega^2)\bigr](a_j)_{j\in J_g}
 =F_g^\top\bm p+O_{\epsilon,g,C}(\omega).
\end{equation}
The same equation holds directly when $J_g=\{1,\dots,24\}$. Since $F_g$ has full column rank, $F_g^\top F_g$ is symmetric positive definite with smallest eigenvalue $\lambda_{\min}(F_g^\top F_g)>0$. Because $\gamma\in\mathbb R$, every $v\in\mathbb C^{|J_g|}$ satisfies
\[
 \kappa\omega\lambda_{\min}(F_g^\top F_g)|v|^2
 =\left|\operatorname{Im}\bigl(v^*[(g-\gamma)I-\ii\kappa\omega F_g^\top F_g]v\bigr)\right|
 \le|v|\,\bigl|[(g-\gamma)I-\ii\kappa\omega F_g^\top F_g]v\bigr|,
\]
which implies $\bigl\|\bigl[(g-\gamma)I-\ii\kappa\omega F_g^\top F_g\bigr]^{-1}\bigr\|\le C_{\epsilon,g}\omega^{-1}$. Since the remainder matrix in \eqref{eq:field-resonant-equation} has norm $O_{\epsilon,g,C}(\omega^2)$, a Neumann series and the resolvent identity yield
\[
 (a_j)_{j\in J_g}=(A_j)_{j\in J_g}+O_{\epsilon,g,C}(1),
 \qquad
 \left(\sum_{i\notin J_g}|a_i|^2\right)^{1/2}=O_{\epsilon,g,C}(1),
 \qquad |\bm a|=O_{\epsilon,g,C}(\omega^{-1}).
\]
Combining these estimates with the second inequality in \eqref{eq:field-modal}, whose right-hand side is $O_{\epsilon,g,C}(\omega)$ since $\delta=O_{\epsilon,g,C}(\omega^2)$, proves \eqref{eq:field-lineshape}. Finally, at $\omega=\omega_g=\sqrt{\sigma g/\rho}$ (so $\gamma=g$), we have
\[
 (A_j)_{j\in J_g}
 =\frac{\ii}{\kappa\omega_g}(F_g^\top F_g)^{-1}F_g^\top\bm p.
\]
Using the $L^2(D)^3$-orthonormality of $\{\bm\varphi_j\}_{j\in J_g}$ and substituting $\omega_g=\sqrt{\sigma g/\rho}$, we obtain
\[
 \left\|\sum_{j\in J_g}A_j\bm\varphi_j\right\|_{L^2(D)^3}
 =\left(\sum_{j\in J_g}|A_j|^2\right)^{1/2}
 =\sqrt{\frac{\rho}{g}}\,\frac{\bigl|(F_g^\top F_g)^{-1}F_g^\top\bm p\bigr|}{\kappa}\,\sigma^{-1/2},
\]
which completes the proof.
\end{proof}

\begin{remark}\label{rem:force-selection}
By \eqref{eq:field-load-eigenvalue}, the condition $F_g^\top\bm p\ne0$ in Theorem~\ref{thm:displacement} is determined by the inner products $(\bm p,\bm\varphi_j)_{L^2(D)^3}$ for $j\in J_g$. If $F_g=0$ (which holds whenever $J_g$ contains no index from $E^+$ or $A_1^-$ by \eqref{eq:v3-force-identities}), then both the $O(\omega)$ term $-\ii\omega\kappa\mathsf F^\top\mathsf F$ in \eqref{eq:field-radiation} and the leading forcing vector $(\bm p\cdot\mathsf F\bm c_i)_{i\in J_g}$ in \eqref{eq:field-modal} vanish on $J_g$. In this case, the leading nonzero contributions to \eqref{eq:field-modal} on $J_g$ are governed by higher-order terms in $\omega$ of $u^i$ and $\Lambda_e(\omega)$ in \eqref{eq:count-traction-maps}.
\end{remark}

\begin{remark}\label{rem:standing-excitation}
Consider $u^i(x)=\bm e_1\cos((\omega/c_p)x_1)$, which satisfies $\mathcal L_{\lambda,\mu}u^i+\rho\omega^2 u^i=0$ in $\mathbb R^3$. Under $(T_O u)(x)=Ou(O^{-1}x)$ with \eqref{eq:square-actions},
\[
 T_{O_R^2}u^i=-u^i,\qquad T_{O_S}u^i=u^i,\qquad T_{O_H}u^i=u^i.
\]
Among the twelve rows of Table~\ref{tab:basis}, only $E_x^+$ satisfies $(\eta_{R^2},\eta_S,\eta_H)=(-1,1,1)$. By uniqueness of \eqref{eq:elas_system} and invariance under $T_O$, the solution $u$ and \eqref{eq:field-modal} restrict strictly to the three-dimensional $E_x^+$ subspace, decoupling from all other sectors regardless of any degeneracies among the eigenvalues of \eqref{eq:EVP}.

Let $g=g_{E^+,1}$ be the smallest eigenvalue of $K_{E^+}$ in \eqref{eq:QKQ}, with unit eigenvector $v_{E^+,1}=(v_1,v_2,v_3)^\top$ ($v_1\ge0$). By Proposition~\ref{prop:static-scales} and \eqref{eq:Ks2}--\eqref{eq:allHblocks}, for sufficiently small $\epsilon$, $g=O(1)$ is a simple eigenvalue of $K_{E^+}=\frac{\pi R}{m}\ell\,\mathcal H_{E^+}(b_0)+O(1)$, so
\[
 \mathcal H_{E^+}(b_0)v_{E^+,1}
 =\frac{m}{\pi R\ell}\bigl(g v_{E^+,1}+O(1)\bigr)
 =O(\ell^{-1}).
\]
Since the lower-right $2\times2$ submatrix of $\mathcal H_{E^+}(b_0)$ is symmetric positive definite with smallest eigenvalue $d_->0$ in \eqref{eq:dpm}, it follows that $\sqrt{v_2^2+v_3^2}=O(\ell^{-1})$, and hence
\[
 v_{E^+,1}=(1,0,0)^\top+O(\ell^{-1}),
 \qquad
 \left\|\bm\varphi_7-\frac{\bm e_1}{\sqrt{4m}}\right\|_{H^1(D)^3}=O(\ell^{-1}).
\]
By \eqref{eq:field-load-eigenvalue},
\[
 \bm e_1\cdot\mathsf F\bm c_7
 =g(\bm e_1,\bm\varphi_7)_{L^2(D)^3}
 =g\sqrt{4m}+O(\ell^{-1})\ne0
\]
for sufficiently small $\epsilon$. In particular, on the restricted $E_x^+$ subspace the eigenspace associated with $g$ is spanned by $\bm\varphi_7$, and the corresponding single-column matrix $[\mathsf F\bm c_7]\in\mathbb R^{3\times1}$ has full column rank. Fixing such an $\epsilon>0$ and noting that $u^i=\bm e_1+O_\epsilon(\omega^2)$ in $H^2(D)^3$, the proof of \eqref{eq:field-lineshape} in Theorem~\ref{thm:displacement} restricted to $E_x^+$ gives, at $\omega_g=\sqrt{\sigma g/\rho}$,
\begin{equation}\label{eq:standing-wave-amplification}
 u|_D=\frac{\ii(\bm e_1\cdot\mathsf F\bm c_7)}
 {\kappa\omega_g|\mathsf F\bm c_7|^2}\,
 \bm\varphi_7+O_\epsilon(1)
 \quad\text{in }H^1(D)^3.
\end{equation}
Applying $O_R$ in \eqref{eq:square-actions} yields the corresponding formula for $u^i(x)=\bm e_2\cos((\omega/c_p)x_2)$ and $\bm\varphi_8$.
\end{remark}

\end{document}